\documentclass[11pt]{amsart}
\usepackage[a4paper,hmargin=27mm,vmargin=24mm]{geometry}
\usepackage{microtype}
\usepackage{mathtools,amssymb}
\usepackage{booktabs,array,longtable}
\usepackage[dvipsnames]{xcolor}
\usepackage[colorlinks=true,linkcolor=MidnightBlue,citecolor=MidnightBlue,urlcolor=MidnightBlue]{hyperref}
\hypersetup{
  pdftitle={A proof of Markel's S3 conjecture},
  pdfauthor={Marco Damele},
  pdfsubject={Markel's S3-conjecture and Kourovka Notebook Problem 16.3},
  pdfkeywords={conjugacy class sizes, finite groups, rational groups, AI-assisted proof, exact verification}
}
\ifdefined\pdfgentounicode
  \input{glyphtounicode}
\fi

\newtheorem{theorem}{Theorem}
\newtheorem{lemma}[theorem]{Lemma}
\newtheorem{proposition}[theorem]{Proposition}
\newtheorem{corollary}[theorem]{Corollary}
\DeclareMathOperator{\Aut}{Aut}
\DeclareMathOperator{\Inn}{Inn}
\DeclareMathOperator{\Out}{Out}
\DeclareMathOperator{\Soc}{Soc}
\DeclareMathOperator{\Rad}{Rad}

\DeclareMathOperator{\PSL}{PSL}
\DeclareMathOperator{\PSU}{PSU}
\DeclareMathOperator{\PSp}{PSp}
\DeclareMathOperator{\Sp}{Sp}
\DeclareMathOperator{\GL}{GL}
\DeclareMathOperator{\lcm}{lcm}
\DeclareMathOperator{\ord}{ord}
\newcommand{\E}{\mathbb E}
\newcommand{\Prob}{\mathbb P}

\newcommand{\certificatefile}{\nolinkurl{verifica_Kourovka_16_3.js}}
\newcommand{\gapfile}{\nolinkurl{regenerate_inputs.g}}
\allowdisplaybreaks[2]
\AtBeginDocument{\lefthyphenmin=2\relax\righthyphenmin=3\relax}

\title[Markel's \(S_3\) conjecture]{A proof of Markel's \(S_3\) conjecture}
\author{Marco Damele}
\address{University of Cagliari, Cagliari, Italy}
\email{marco.damele@unica.it}

\begin{document}
\begin{abstract}
We prove Markel's \(S_3\)-conjecture. A finite group whose distinct
conjugacy classes have different cardinalities is either trivial or
isomorphic to \(S_3\). In a minimal counterexample, a nontrivial cyclic
subgroup that is a Hall subgroup of its own centralizer has a direct
complement of order at most six. We combine this restriction with the
composition factors of rational groups and with probability identities
for classes above a quotient class. Logarithmic moments exclude large
primes. A companion program checks the finite comparisons with
exact arithmetic, and a second program in GAP reconstructs the
exceptional class data and checks the lists of admissible outer
subgroups. We describe how ChatGPT contributed to the proof and its
computational verification.
\end{abstract}
\maketitle

\section{Introduction}

A finite group is \emph{anti-homogeneous} if the map from its
conjugacy classes to their cardinalities is injective. Markel
asked whether \(S_3\) is the only nontrivial finite group with this
property \cite{markel}. The question is Problem~16.3 in the
\emph{Kourovka Notebook} \cite{kourovka}. Zhang \cite{zhang} and
Kn\"orr, Lempken and Thielcke \cite{knorr} settled the soluble case.
Arad, Muzychuk and Oliver \cite{amo} obtained structural constraints
on a minimal counterexample. Zhou and Gorshkov \cite{zhou} settled
the case where all prime divisors of the group order belong to
\(\{2,3,5\}\).

\begin{theorem}\label{thm:main}
Let \(G\) be a finite group. If any two distinct conjugacy classes
of \(G\) have different cardinalities, then \(G\cong 1\) or
\(G\cong S_3\). Conversely, both \(1\) and \(S_3\) have this property.
\end{theorem}

The proof divides the possibilities for a minimal counterexample
according to the largest prime divisor of its order. Two facts relate
conjugacy classes to the structure of its quotients. The Hall complement
lemma restricts a quotient centralizer by identifying a smaller
anti-homogeneous group inside the original centralizer. The reciprocal
identity for classes above a quotient class compares the probability
of an event in the quotient with the probability available from
centralizer orders in the original group.

These facts serve different cases. Alternating chief factors force
large logarithmic moments when the largest prime is large. For the
remaining primes, restrictions on the socle and its automorphisms
reduce the possible centralizer orders to explicit reciprocal-sum
comparisons. The case with quotient \(S_7\) is settled by the action
on the soluble radical. Section~\ref{sec:mainproof} combines the
exclusion propositions to prove Theorem~\ref{thm:main}.

Section~\ref{sec:ai-verification} describes the use of ChatGPT and
the verification procedure. It includes a comparison for \(S_8\)
that can be checked directly from its cycle partitions.
Appendix~\ref{sec:certificate} specifies the exact inequalities
and explains how to reconstruct the exceptional class data
from explicit permutation groups.

\section{Preliminary results on centralizers}\label{sec:minimal}

For a finite group \(G\) and \(g\in G\), put \(d(g)=|C_G(g)|\)
when the ambient group is specified. We write \([g]_G\) for the
conjugacy class of \(g\) and \(g^x=x^{-1}gx\).
For a positive integer \(a\), let \(\pi(a)\) be its prime
support and \(v_r(a)\) its \(r\)-adic valuation. For a finite
group \(X\), put \(\pi(X)=\pi(|X|)\). The \(\mathcal P\)-part of
\(a\) is \(a_{\mathcal P}=\prod_{r\in\mathcal P}r^{v_r(a)}\).
For a set of primes \(\mathcal P\), let \(O_{\mathcal P}(G)\) denote
the largest normal subgroup of \(G\) with order supported on
\(\mathcal P\). The quotient \(G/O_{\mathcal P}(G)\) has no
nontrivial normal \(\mathcal P\)-subgroup, since the inverse image
of such a subgroup would still be a normal \(\mathcal P\)-subgroup.
For a prime \(p\), write \(p^+\) for the next prime after \(p\).

\begin{lemma}[Rationality and composition factors]\label{lem:rational}
Let \(G\) be a finite anti-homogeneous group and \(Q\) any quotient
of \(G\), including \(G\) itself. Then \(Q\) is rational. Each abelian
composition factor of \(Q\) has order \(2,3\) or \(5\). Each nonabelian
composition factor of \(Q\) is isomorphic to an alternating group
\(A_n\) with \(n\ge5\) or to one of
\[
 \PSp_4(3),\quad \Sp_6(2),\quad
 \Omega_8^+(2),\quad \PSL_3(4),\quad \PSU_4(3).
\]
The five displayed groups have prime divisors at most \(7\).
For every nonabelian simple group in this list, including the
alternating groups, the outer automorphism group has prime
support in \(\{2,3\}\). In particular \(\pi(\Rad(Q))\subseteq\{2,3,5\}\).
\end{lemma}

\begin{proof}
If \(\gcd(u,|g|)=1\), then \(g\) and \(g^u\) generate the same cyclic
group. Their centralizers are equal. Their class sizes are therefore
equal, so anti-homogeneity forces \(g\) and \(g^u\) to be conjugate.
This is the power description of a \emph{rational group}. It
agrees with rationality of all character values, because the
cyclotomic Galois automorphism corresponding to \(u\) sends
\(\chi(g)\) to \(\chi(g^u)\) and the irreducible characters
separate the classes. For a quotient \(Q\) of \(G\) and
\(\bar g\in Q\), choose a lift \(g\).
Every exponent coprime to \(|\bar g|\) is congruent modulo
\(|\bar g|\) to one coprime to \(|g|\), by surjectivity of the
reduction map on units for a divisor. Thus rationality passes to \(Q\).

The conclusions on abelian composition factors follow by applying
Guo, Liu and Xiong \cite[Theorem~1.1]{guo} to \(Q\).
The composition factors of \(\Rad(Q)\) occur among these abelian factors.
The list of nonabelian composition factors is the theorem of Feit
and Seitz \cite[Theorem~B]{feit}.

The order and outer automorphism assertions follow from the
orders and automorphism groups of the listed simple groups
\cite{feit,atlas}.
\end{proof}

\begin{lemma}[Central Hall complements]\label{lem:hall}
Let \(G\) be a finite anti-homogeneous group of least order
among those isomorphic to neither \(1\) nor \(S_3\).
Let \(T\lhd G\), write \(Q=G/T\), and take \(x_0\in Q\) of order
\(m>1\) with \(\gcd(m,|T|)=1\). If
\[
   |C_Q(x_0)|_{\pi(m)}=m,
\]
then \(x_0\) lifts to an element \(x\in G\) of order \(m\).
For such a lift,
\[
 C_G(x)=\langle x\rangle\times H,\qquad H\cong 1
 \ \text{or}\ S_3 .
\]
The map \(C_G(x)\to C_Q(x_0)\) is onto, and
\(H/C_T(x)\cong C_Q(x_0)/\langle x_0\rangle\).
\end{lemma}

\begin{proof}
Let \(K\) be the inverse image of \(\langle x_0\rangle\) in \(G\).
The subgroup \(T\) is a normal Hall subgroup of \(K\), so
Schur--Zassenhaus gives a complement mapping isomorphically onto
\(\langle x_0\rangle\). Take \(x\) in that complement mapping to
\(x_0\). If \(gT\in C_Q(x_0)\), then \(\langle x^g\rangle\) and
\(\langle x\rangle\) are both complements to \(T\) in \(K\).
They are conjugate by an element of \(T\), since the quotient is
cyclic. Choose \(t\in T\) with \(\langle x^{gt}\rangle=\langle x\rangle\).
The elements \(x^{gt}\) and \(x\) have the same image \(x_0\), and
the map on \(\langle x\rangle\) is injective. Thus \(x^{gt}=x\).
This proves surjectivity of the map of centralizers.

Its kernel \(C_T(x)\) has order prime to \(m\). Consequently
\(|C_G(x)|_{\pi(m)}=m\). The subgroup \(\langle x\rangle\) is
a central Hall subgroup of \(C_G(x)\), so Schur--Zassenhaus
gives a complement \(H\). Centrality gives the direct product.
For \(u\in H\), the commuting factors \(x,u\) of \(xu\) have
coprime orders and are powers of \(xu\). It follows that
\[
 C_G(xu)=C_G(x)\cap C_G(u)=\langle x\rangle\times C_H(u).
\]
Suppose \(u,v\in H\) have centralizers of the same order in \(H\).
Then \(xu\) and \(xv\) have centralizers of the same order in \(G\).
A conjugator taking \(xu\) to \(xv\) must take the
\(\pi(m)\)-part \(x\) to itself and \(u\) to \(v\).
It lies in \(\langle x\rangle\times H\), whose cyclic factor
acts trivially on \(H\). Hence \(u,v\) are conjugate in \(H\).
This proves that \(H\) is anti-homogeneous. Since \(m>1\),
it has smaller order than \(G\), giving \(H\cong1\) or \(S_3\).

The map from \(H\) onto \(C_Q(x_0)/\langle x_0\rangle\) has kernel
\(C_T(x)\). Indeed, an element of \(H\) mapping into
\(\langle x_0\rangle\) has trivial image, by coprimeness of its
order to \(m\). Conversely, \(C_T(x)\) has order prime to \(m\)
and thus lies in \(H\).
\end{proof}

The quotients of \(S_3\) are \(1,C_2,S_3\). Thus the lemma
excludes any \(x_0\) satisfying its order hypothesis for which
\(C_Q(x_0)/\langle x_0\rangle\) is outside this list.
For example, a \(5\)-cycle in \(S_7\) has centralizer
\(C_5\times S_2\). If \(5\nmid |T|\), the complement must be
\(S_3\), because its quotient is \(C_2\), and its kernel
\(C_T(x)\) is the subgroup of order \(3\). We will use this
example with \(T=R\).

\begin{lemma}[The action on the socle]\label{lem:socle}
Let \(Q\) be a finite group with \(\Rad(Q)=1\), and put \(N=\Soc(Q)\).
Then \(N\) is a direct product of nonabelian simple groups, and
conjugation identifies \(Q\) with a subgroup of \(\Aut(N)\) containing
\(\Inn(N)=N\). Under this identification \(Q\) is the inverse image
of its image in \(\Aut(N)/N\). The kernel of the factor permutation
action of \(Q/N\) embeds in the product of the outer automorphism
groups of the simple factors of \(N\).
\end{lemma}

\begin{proof}
If a finite group \(Q\) has trivial soluble radical, its
minimal normal subgroups are products of nonabelian simple
groups. Their product is the socle \(N=\Soc(Q)\). Distinct
minimal normal subgroups commute, so \(N\) is itself a direct
product of nonabelian simple groups. Its centralizer in \(Q\)
is trivial. Otherwise the centralizer, being normal, would
contain a minimal normal subgroup of \(Q\) inside
\(N\cap C_Q(N)=Z(N)=1\). Conjugation thus embeds \(Q\) in
\(\Aut(N)\), with \(N\) identified with the inner automorphism
group of \(N\). As \(Q\) contains \(N\), it is the full inverse
image of its image in \(\Aut(N)/N\). Automorphisms permute
isomorphic factors. The kernel of the factor permutation action
on \(\Aut(N)/N\) lies in the product of the outer automorphism
groups of the factors.
\end{proof}

\begin{corollary}[Primes occurring to the first power]\label{cor:firstpower}
Let \(G\) be a finite anti-homogeneous group of least order
among those isomorphic to neither \(1\) nor \(S_3\).
Put \(R=\Rad(G)\). If \(r\ge7\) is prime and \(v_r(|G|)=1\),
then \(G/R\) is almost simple and its socle has order divisible by \(r\).
\end{corollary}

\begin{proof}
Write \(Q=G/R\) and \(N=\Soc(Q)\). By Lemma~\ref{lem:rational},
\(r\nmid |R|\), so \(v_r(|Q|)=1\). Lemma~\ref{lem:socle} applies to \(Q\). Every element \(x_0\in Q\) of order \(r\)
satisfies \(|C_Q(x_0)|_{\{r\}}=r\). By Lemma~\ref{lem:hall},
the order of \(C_Q(x_0)/\langle x_0\rangle\) is at most \(6\).

First suppose \(r\mid |N|\). Take \(x_0\) of order \(r\) in one
simple factor. Each other factor commutes with \(x_0\) and
intersects \(\langle x_0\rangle\) trivially. It would therefore
embed in a group of order at most \(6\), which is impossible.
Thus \(N\) has just one factor.

If \(r\nmid |N|\), an element \(x_0\) of order \(r\) must act
nontrivially on the factors. Indeed, a factor-preserving
element of order \(r\) modulo \(N\) would give such an element in
a product of outer automorphism groups, and \(r\ge7\) rules this
out. Choose an \(r\)-cycle on the factors. After traversing this
cycle the product of the coordinate isomorphisms is the
identity, since \(x_0^r=1\). Every element of the first factor
therefore determines, by transport around the cycle, an
\(x_0\)-fixed tuple. These tuples form a copy of a nonabelian
simple group in \(C_N(x_0)\). It embeds in
\(C_Q(x_0)/\langle x_0\rangle\), as \(x_0\notin N\), again a
contradiction.
\end{proof}

\begin{lemma}[Conjugacy classes above a quotient class]\label{lem:fibers}
Let \(G\) be finite, \(T\lhd G\), \(Q=G/T\), and \(g\in G\).
Put \(g_0=gT\). Then
\begin{equation}\label{eq:fiber}
 \sum_{\substack{[u]_G\\ uT\in[g_0]_Q}}\frac{1}{d(u)}
 =\frac{1}{|C_Q(g_0)|}.
\end{equation}
In particular
\[
 |g_0|\mid d(g),\qquad |C_Q(g_0)|\le d(g),
 \qquad d(g)\mid |T|\,|C_Q(g_0)|.
\]
\end{lemma}

\begin{proof}
The preimage of a class of \(Q\) has the probability of that class
in \(Q\), since the fibers on elements all have size \(|T|\).
The preimage is a union of classes of \(G\), and a class \([u]_G\)
has probability \(1/d(u)\). This proves \eqref{eq:fiber}.
Its summand for \([g]_G\) gives \(d(g)\ge |C_Q(g_0)|\).
The map \(C_G(g)\to C_Q(g_0)\) has kernel \(C_T(g)\), so
\(d(g)\mid |T|\,|C_Q(g_0)|\). Finally \(|g_0|\mid |g|\mid d(g)\).
\end{proof}

For an example of \eqref{eq:fiber}, take \(S_3\to S_3/A_3=C_2\).
The quotient identity class has probability \(1/2\).
The identity class and the class of \(3\)-cycles of \(S_3\)
lie above it and contribute \(1/6+1/3=1/2\). The other
quotient class has the transposition class above it, contributing
\(1/2\). Both quotient classes have the same size.

For prime support \(\mathcal P\) and bounds
\(e_r\in\mathbb{Z}_{\ge0}\cup\{\infty\}\), define
\[
 \mathcal D(\mathcal P,e)=
   \{d\ge1:\pi(d)\subseteq\mathcal P,\ v_r(d)\le e_r\},
 \qquad
 Z(\mathcal P,e)=\prod_{r\in\mathcal P}\sum_{j=0}^{e_r}r^{-j}.
\]
An unspecified exponent bound is \(\infty\). Each \(d\) in this
set corresponds to one choice of exponents in the product.
Hence \(Z(\mathcal P,e)=\sum_{d\in\mathcal D(\mathcal P,e)}1/d\).
Put \(\mathcal P_p=\{r\le p:r\text{ prime}\}\) and
\(Z(p)=Z(\mathcal P_p,\infty)\).

\begin{lemma}[Reciprocal bound]\label{lem:reciprocal}
Let \(G\) be a finite anti-homogeneous group, let \(g\) be uniformly
distributed in \(G\), and let \(E\subseteq G\). Suppose
\(\mathcal D\) is a set of positive integers such that \(d(g)\in\mathcal D\)
whenever \(g\in E\). Then
\begin{equation}\label{eq:event}
    \Prob(g\in E)\le \sum_{d\in\mathcal D}\frac1d.
\end{equation}
\end{lemma}

\begin{proof}
A class with denominator \(d\) contributes at most \(1/d\) to the
probability of \(E\), even if only part of the class belongs to \(E\).
Anti-homogeneity gives at most one class for each denominator.
\end{proof}

In particular, for an event in \(Q=G/T\) one can compare its
probability in \(Q\) with \eqref{eq:event} applied to its preimage
in \(G\). Lemma~\ref{lem:fibers} gives the restrictions on the
denominators of that preimage.

When an automorphism \(g_0\) permutes the factors of a direct product \(N\), follow the
isomorphisms from one factor to the next until returning to
the first. We call their composite the \emph{return
automorphism}. For instance, when \(g_0\) acts on two copies
of \(S\) by \((x,y)\mapsto(\beta(y),\alpha(x))\), its square
acts on the first factor by \(\beta\alpha\). A fixed tuple is
of the form \((x,\alpha(x))\) with
\(x\in C_S(\beta\alpha)\). This gives both the order of the
action and the number of fixed tuples.

\begin{lemma}[Centralizers from factor cycles]\label{lem:cycles}
Let \(G\) be finite, \(T\lhd G\), and \(Q=G/T\) be nontrivial
with \(\Rad(Q)=1\). Set \(N=\Soc(Q)\). For \(g\in G\) write
\(g_0=gT\). On cycle \(i\) of \(g_0\) on the simple factors
of \(N\), let \(\ell_i\) be the length. Let \(\alpha_i\) be the return on a chosen initial
factor \(S_i\), and put
\[
 a_i=|\alpha_i|,\qquad b_i=\ord(\alpha_i\Inn(S_i)),\qquad
 c_i=|C_{S_i}(\alpha_i)|,\qquad m=\lcm_i(\ell_i b_i).
\]
Then
\begin{align}
 |g_0|&=\lcm_i(\ell_i a_i)\mid d(g),
 & d(g)&\ge m\prod_i c_i. \label{eq:cycles}
\end{align}
For any prime \(r\nmid |T||Q/N|\),
\(v_r(d(g))\le\sum_i v_r(c_i)\).
We have \(c_i\ge2\), \(b_ic_i\ge3\) and, if \(9\mid |S_i|\),
\(b_ic_i\ge4\). For \(S_i=A_n\) with \(n\ge7\) we also have
\begin{equation}\label{eq:alt}
    c_i\ge (n-1)/2,\qquad b_ic_i\ge n-3.
\end{equation}
\end{lemma}

\begin{proof}
A power trivial on a factor cycle must first move each
factor back to itself, so its exponent is a multiple of
\(\ell_i\). The power \(\ell_i\) acts at the starting factor by
\(\alpha_i\) and on each other factor by a conjugate action.
Thus the order on this cycle is
\(\ell_i a_i\). Taking the least common multiple gives
\(|g_0|\). In \(\Aut(N)/N\) the same reasoning uses the
outer automorphisms and gives \(|g_0N|=m\).

A fixed tuple on cycle \(i\) is uniquely determined by a
fixed point of \(\alpha_i\) in \(S_i\). Since the cycles are
disjoint, \(|C_N(g_0)|=\prod_i c_i\). The centralizer in \(Q\)
maps to \(Q/N\) with that kernel, and its image contains
\(\langle g_0N\rangle\). Consequently
\[
    |C_Q(g_0)|\ge |g_0N|\,|C_N(g_0)|=m\prod_i c_i .
\]
If \(r\nmid|Q/N|\), its \(r\)-valuation is that of
\(|C_N(g_0)|\). Together with the inequality and divisibility
after \eqref{eq:fiber}, these facts prove the assertions about
\(d(g)\).

By Rowley's theorem \cite{rowley} an automorphism of a
nonabelian simple group has a nonidentity fixed point. Thus
\(c_i\ge2\). To improve \(b_i c_i\) when \(b_i=1\), let
\(s\in S_i\) represent the inner return. If
\(|C_{S_i}(s)|=r\in\{2,3\}\), then \(s\) has order \(r\) and
\(C_{S_i}(s)=\langle s\rangle\). For a Sylow \(r\)-subgroup
\(P\) containing \(s\), \(1<Z(P)\le\langle s\rangle\) forces
\(s\in Z(P)\), so \(P=\langle s\rangle\). This is impossible
for \(r=3\) when \(9\mid |S_i|\). For \(r=2\), an involution
in a group of order twice an odd number acts by an odd
permutation in the regular action. The resulting nontrivial
sign homomorphism contradicts simplicity. If \(b_i>1\),
\(b_ic_i\ge4\) already.

For the alternating estimates, use
\(\Aut(A_n)=S_n\) and let
\(z=\prod_j j^{m_j}m_j!\) be the symmetric centralizer
order of the return permutation. This formula counts
rotations of the cycles and permutations of the \(m_j\)
cycles of each length \(j\). If \(f\) points are fixed and
\(u=n-f>0\), the product of the nontrivial cycle lengths is
at least their sum \(u\). Thus \(z\ge f!u\ge n-1\).
Here \(u\ge2\), and for \(f\ge2\) the last inequality follows
from \((f!-1)u\ge f-1\). The identity has \(z=n!\).
Since \(c_i\ge z/2\), this proves the first bound.

If the return is odd, then \(b_i=2\) and \(b_i c_i=z\).
If it is even and its symmetric centralizer has only even
permutations, then \(b_ic_i=z\) as well. Otherwise it
is even, \(b_i=1\), and \(c_i=z/2\). We show
\(z\ge2(n-3)\) in this last case. If there is an even
cycle length, there are at least two even cycles. Group
the nontrivial cycle lengths into two collections, each
with sum at least \(2\), and denote the sums by \(a,b\).
The product is at least \(ab\ge2(u-2)\). Hence
\(z\ge 2 f!(u-2)\ge2(n-3)\), as \(u\ge4\).
If all cycle lengths are odd, an odd element of the
centralizer must exchange cycles of equal length. A
repeated length \(j>1\) gives \(z\ge2f!u\).
If only length \(1\) is repeated, \(f\ge2\) and
\(z\ge f!u\ge2(n-3)\) for \(u>0\). The identity satisfies
the same bound. This proves \eqref{eq:alt}.
\end{proof}

\begin{corollary}[A sum bound from the factor cycles]\label{cor:cyclesum}
Let \(G\) be finite, \(T\lhd G\), and \(Q=G/T\) be nontrivial
with \(\Rad(Q)=1\). Let \(g\in G\), and let \(\ell_i,b_i,c_i\)
be the data of Lemma~\ref{lem:cycles} for the factor cycles of
\(gT\) on \(\Soc(Q)\). Then
\begin{equation}\label{eq:sumcycles}
       d(g)\ge \sum_i\ell_i b_i c_i.
\end{equation}
More generally, for every nonempty set \(I\) of factor cycles,
\[
 d(g)\ge
    \left(\sum_{i\in I}\ell_i b_i c_i\right)\prod_{i\notin I}c_i .
\]
\end{corollary}

\begin{proof}
For integers \(c_i\ge2\), the product is at least the sum,
by induction from \(ab\ge a+b\) for \(a,b\ge2\).
For one term the two agree. Since
\(\lcm_i(\ell_i b_i)\ge\ell_j b_j\) for every \(j\),
\eqref{eq:cycles} gives the claimed bounds, taking the sum over
all cycles or just the cycles in \(I\).
\end{proof}

\begin{lemma}[Centralizers of tuples of prime cycles]\label{lem:markers}
Let \(G\) be a finite anti-homogeneous group of least order
among those isomorphic to neither \(1\) nor \(S_3\).
Let \(T\lhd G\) and suppose \(Q=G/T\) has \(\Rad(Q)=1\) and
\(\Soc(Q)\cong A_n^h\), with \(n\ge7\) and \(h\ge1\).
Then there do not exist \(h\) distinct odd primes \(r_i\), all
prime to \(|T|\), with \(n/2<r_i\le n\) and at least one
\(r_i\le n-4\).
\end{lemma}

\begin{proof}
Take \(x_0\in A_n^h\) whose entry in coordinate \(i\) is an
\(r_i\)-cycle. Its order is \(m=\prod_i r_i\). A
centralizing automorphism fixes each coordinate, because the
orders \(r_i\) are distinct. In coordinate \(i\) its action
is therefore in the symmetric centralizer
\(C_{r_i}\times S_{n-r_i}\). Since every \(r_j>n/2\ge n-r_i\),
the \(\pi(m)\)-part of the order of the product of these
centralizers is \(m\). It follows that
\(|C_Q(x_0)|_{\pi(m)}=m\), using also \(\langle x_0\rangle\le C_Q(x_0)\).
For the coordinate with \(n-r_i\ge4\), the subgroup \(A_{n-r_i}\)
on the unused points lies in \(C_N(x_0)\) and meets
\(\langle x_0\rangle\) trivially. Its order is at least \(12\).
This contradicts the bound \(6\) for
\(|C_Q(x_0)/\langle x_0\rangle|\) in Lemma~\ref{lem:hall}.
\end{proof}

\begin{lemma}[Coprime powers in split alternating classes]\label{lem:splits}
Let \(n\ge5\) and \(z\in A_n\) have distinct odd cycle lengths,
including its fixed points as cycles of length \(1\). Suppose one of
the lengths is an odd prime \(r\), and every other length is prime
to \(r\). Then the \(S_n\)-class of \(z\) splits into two \(A_n\)-classes,
and some power with exponent prime to \(|z|\) interchanges them.
\end{lemma}

\begin{proof}
A permutation with distinct odd cycle lengths has
an entirely even symmetric centralizer, so its
symmetric class splits in the alternating group.
On a cycle of odd prime length \(r\), label the
points by \(\mathbb F_r\) so that the cycle acts by
translation by \(1\). Multiplication by a primitive
root modulo \(r\) conjugates the cycle to a
coprime power, and acts as one \((r-1)\)-cycle on
the nonzero points. This conjugator is odd. If
the other lengths are coprime to \(r\), take the
same power on the \(r\)-cycle and exponent \(1\)
on the other cycles by the Chinese remainder
theorem. The two split classes are interchanged
by that power.
\end{proof}

\section{Small centralizers and homogeneous alternating socles}\label{sec:homogeneous}

For \(p=7,11,13\), set \(M_p=24,40,64\), respectively.
For primes in \([17,131]\), define \(M_p\) as follows.
\begin{center}
\begin{tabular}{@{}lrrrrrrrrr@{}}
\toprule
\(p\) & 17 & 19 & 23 & 29 & 31 & 37 & 41 & 43 & 47\\
\(M_p\) & 98 & 136 & 192 & 255 & 338 & 425 & 528 & 651 & 800\\
\bottomrule
\end{tabular}
\end{center}
For \(53\le p\le131\) take \(M_p=(p-1)^2/2-1\).

\begin{lemma}[Small centralizers]\label{lem:smallcentralizer}
Let \(G\ne1\) be a finite anti-homogeneous group and
\(p=\max\pi(G)\). For any integer \(M\ge1\) such that
\begin{equation}\label{eq:tail}
 Z(p)-\sum_{\substack{1\le d\le M\\ \pi(d)\subseteq\mathcal P_p}}
                      \frac1d<1,
\end{equation}
there is \(g\in G\) with \(d(g)\le M\).
In particular, this holds with \(M=M_p\) for
\(p\in\{7,11,13\}\) and for \(17\le p\le131\).
\end{lemma}

\begin{proof}
All denominators \(d(g)\) have prime support in \(\mathcal P_p\).
If all exceeded \(M\), applying Lemma~\ref{lem:reciprocal} with
\(E=G\) would bound \(1\) by the left side of \eqref{eq:tail}.
The finite comparisons \eqref{eq:tail} for \(M_p\) are checked in
Appendix~\ref{sec:algorithm}. For example, when \(p=7\),
\(Z(7)=2\cdot(3/2)\cdot(5/4)\cdot(7/6)=35/8\). The sum for \(M_7=24\)
uses the integers
\[
 1,2,3,4,5,6,7,8,9,10,12,14,15,16,18,20,21,24.
\]
The resulting tail is \(325/336<1\).
\end{proof}

\begin{proposition}[The homogeneous alternating quotient]\label{prop:homogeneous}
Let \(G\) be a finite anti-homogeneous group of least order
among those isomorphic to neither \(1\) nor \(S_3\).
Set \(p=\max\pi(G)\) and assume \(17\le p\le131\).
Use \(M=M_p\) from Lemma~\ref{lem:smallcentralizer} and put
\[
B=\max(7,\lfloor M/p\rfloor+4),\qquad
T=O_{\mathcal P_B}(G),\qquad Q=G/T,\qquad N=\Soc(Q).
\]
Then \(\Rad(Q)=1\), and
\[
N\cong A_n^h,\qquad
 p\le n<p^+,\qquad h\ge2,\qquad h(n-3)\le M,\qquad h\le B.
\]
\end{proposition}

\begin{proof}
Put \(R=\Rad(G)\). If \(v_p(|G|)=1\), Corollary~\ref{cor:firstpower}
shows that the socle of \(G/R\) is one simple factor with order divisible by \(p\). It
must be \(A_n\) with \(p\le n<p^+\), by the composition
factor list. For each \(p,n\) in this finite range the
script finds a prime \(r\) with \(n/2<r\le n-4\).
By Lemma~\ref{lem:rational} such a prime is coprime to \(|R|\),
so Lemma~\ref{lem:markers} excludes the case \(v_p(|G|)=1\).

Here \(B<p\) by \(M<(p-1)^2/2\),
so \(v_p(|Q|)=v_p(|G|)\ge2\). The soluble radical of \(Q\)
has prime divisors in \(\{2,3,5\}\) and is therefore trivial.
Each simple factor of the socle is \(A_a\) for \(a>B\):
a forbidden type would give a normal subgroup of \(Q\)
when we multiply all factors of that type.

By Lemma~\ref{lem:smallcentralizer}, choose \(g\) with \(d(g)\le M\).
Denote its image by \(g_0\).
If the factor permutation image of \(Q\) had order divisible
by \(p\), an element of order \(p\) in that image would move
at least \(p\) factors of one type \(A_a\) in one orbit.
The \(g_0\)-cycles within that orbit contribute at least
\(p(a-3)>M\) by \eqref{eq:alt} and \eqref{eq:sumcycles}.
For the strict inequality, \(a-3\ge B-2>M/p\).
The remaining part of the outer group has no prime divisor
\(p\), so all \(p\)-divisibility in \(|Q|\) comes from
the simple factors.

By Bertrand's postulate \(p^+<2p\), so a factor \(A_n\)
with \(p\le n<p^+\) has \(p\)-valuation \(1\).
There are at least two such factors. Their cycles
contribute at least \(2(p-3)\) to the lower bound. If an
additional factor \(A_a\) without \(p\) occurs, the cycle
containing it supplies an extra multiplier at least
\((a-1)/2\). This gives
\[
   d(g)\ge(p-3)(a-1)>M,
\]
since \(a-1\ge B>M/p+3\) and \(M/p<p-3\). Thus all
factors have order divisible by \(p\).

If \(g_0\) had at least two cycles on the factors and some
\(b_i=2\), then \(m\ge2\) and \(d(g)\ge
2((p-1)/2)^2\) by \eqref{eq:cycles}. If all \(b_i=1\),
then two cycles give \(d(g)\ge(p-3)^2\), which is at least
\((p-1)^2/2\) for \(p\ge17\). Both contradict the choice of
\(M\). A single cycle can only permute isomorphic factors.
Consequently \(N=A_n^h\) and \(d(g)\ge h(n-3)\).
Finally,
\[
  h\le \frac M{p-3}
  =\frac Mp+\frac{3M}{p(p-3)}
  <\frac Mp+3<B .
\]
\end{proof}

\begin{proposition}[Exclusion of the primes from 17 to 47]\label{prop:prime17}
Let \(G\) be a finite anti-homogeneous group of least order
among those isomorphic to neither \(1\) nor \(S_3\).
Let \(p=\max\pi(G)\).
Then \(p\) does not lie in the interval \([17,47]\).
\end{proposition}

\begin{proof}
Assume \(17\le p\le47\), and take \(M,B,T,Q\) from
Proposition~\ref{prop:homogeneous}. With \(N=\Soc(Q)\cong A_n^h\),
the proposition leaves a finite list of pairs \((n,h)\). The script first
tries Lemma~\ref{lem:markers} with primes greater than
\(B\). For the remaining pairs, \(Q/N\) embeds in
\(C_2\wr S_h\), so neither \(|T|\) nor \(|Q/N|\) has a
prime factor \(r>B\). We can therefore use
\[
 v_r(d(g))\le h v_r(n!)
 \quad\text{globally},\qquad
 v_r(d(g))\le\sum_i v_r(c_i)
 \quad\text{for a specified return configuration}.
\]
For a candidate \(d\) below \((p-1)^2/2\), the same
two-cycle argument as in the proof of the proposition
forces a single cycle. Thus \(h\mid d\),
\(d\ge h(n-3)\), and the return must satisfy
\(a\mid d/h\) and \(bc\le d/h\). Testing these conditions
eliminates many denominators. The remaining test uses
all partitions of \(h\) and the local restrictions
\eqref{eq:cycles}, with cutoff \(300\). Appendix~\ref{sec:algorithm}
describes how the finite tests give strict upper bounds
below \(1\) while retaining the entire unrestricted tail.

Each remaining pair therefore contradicts Lemma~\ref{lem:reciprocal}
applied to the whole group.
\end{proof}

\section{Logarithmic moments and primes at least 53}\label{sec:moments}

For integers \(s\ge1\) and \(p\ge2\), put
\[
 U_s(p)=\sum_{\pi(d)\subseteq\mathcal P_p}\frac{(\log d)^s}{d}.
\]
For \(p\ge7\), define
\[
 L_1(p)=\sum_{j=2}^{p-2}\frac{\log j}{j}-\log 2.
\]
Also define \(D_s(p)=\sum_{a\le p-2}[z^a]B_s(z)\), where
\[
 F_j(z)=\sum_{\ell\ge2}\frac{(\log\ell)^j}{\ell}z^\ell,\qquad
 B_0(z)=1,\qquad
 B_s(z)=\sum_{j=1}^{s}\binom{s-1}{j-1}F_j(z)B_{s-j}(z).
\]
Only degrees at most \(p-2\) are used in these recurrences.

\begin{lemma}[Upper bounds for logarithmic moments]\label{lem:uppermoments}
Let \(G\ne1\) be finite and anti-homogeneous, let \(p=\max\pi(G)\),
and let \(T\lhd G\). Write \(Q=G/T\). For uniform \(Y\in Q\)
and every integer \(s\ge1\),
\begin{equation}\label{eq:momentupper}
 \E[(\log|C_Q(Y)|)^s]\le U_s(p).
\end{equation}
\end{lemma}

\begin{proof}
Choose \(g\) uniformly in \(G\) and set \(Y=gT\).
Lemma~\ref{lem:fibers} gives \(d(g)\ge|C_Q(Y)|\).
Expand \(\E[(\log d(g))^s]\) by the classes of \(G\).
A class with denominator \(d\) contributes \((\log d)^s/d\),
and each denominator occurs at most once.
All denominators are supported on \(\mathcal P_p\), giving the bound.
\end{proof}

\begin{lemma}[Moments from a normal alternating product]\label{lem:altmoments}
Let \(Q\) be a finite group with a normal subgroup \(N\cong A_n^h\),
where \(n\ge7\) and \(h\ge1\). Let \(Y\) be uniform in \(Q\)
and \(p\) an integer with \(7\le p\le n\). Then
\begin{equation}\label{eq:firstmoment}
 \E\log|C_Q(Y)|\ge L_1(p).
\end{equation}
If \(h\ge2\), this lower bound improves to \((3/2)L_1(p)\).
For every integer \(s\ge1\),
\begin{equation}\label{eq:highmoment}
 \bigl(\E[(\log|C_Q(Y)|)^s]\bigr)^{1/s}\ge D_s(p)^{1/s}-\log2.
\end{equation}
\end{lemma}

\begin{proof}
\medskip
\noindent\textit{The first moment.}\quad Choose a coset of \(N\) in \(Q\) and condition \(Y\) on
this coset. Multiplying its representative by a uniform
element of \(N\) gives independent, uniform coordinates
in \(A_n\). The factor permutation of \(Y\) is fixed.
On each factor cycle the return is a product of the
corresponding coordinate automorphisms. Each coordinate is
uniform in a prescribed parity coset in \(S_n\), so the
product is uniform in its parity coset. Distinct cycles
use disjoint coordinates. A fixed tuple on a factor cycle is determined by the
first coordinate, which must be fixed by its return.
Thus \(|C_N(Y)|\) is the product of the orders of the
fixed-point groups of the returns.

For a return \(\alpha\), let \(N_j(\alpha)\) count its
\(j\)-cycles and put \(X(\alpha)=\sum_{j\ge2}N_j(\alpha)\log j\).
The symmetric centralizer contains the independent rotations
of these cycles. Passing to \(A_n\) reduces the order by at
most a factor of two, so
\[
       \log |C_{A_n}(\alpha)|\ge X(\alpha)-\log2 .
\]
For \(j\le n-2\), the expected number of \(j\)-cycles is \(1/j\)
within either parity. Indeed, there are \(\binom{n}{j}(j-1)!\)
possible \(j\)-cycles. For a specified one, the permutations
on the \(n-j\) unused points split equally between even and
odd, so the conditional probability of the cycle is
\((n-j)!/n!\). Multiplying gives \(1/j\).
Taking a single return gives \eqref{eq:firstmoment}.
If \(h\ge2\) we can use all the returns. The mean
number of cycles of the factor permutation is at least
\(3/2\). If the permutation group is trivial, it has \(h\ge2\)
cycles on every element. Otherwise, Burnside's lemma gives
a mean of at least one fixed point, and at least half the
permutations are nonidentity and each has a further cycle.
The mean of \(\log|C_N(Y)|\) conditional on a coset is at
least its number of cycles times \(L_1(p)\). Since \(L_1(p)>0\)
for \(p\ge7\), this gives the improved bound.

\medskip
\noindent\textit{Higher moments.}\quad Suppose \(m_j\) distinct \(j\)-cycles are specified for
each \(j\), with \(A=\sum_j jm_j\le p-2\). There are
\(n!/(n-A)!\prod_j j^{-m_j}\) ordered choices of
disjoint cycles of these lengths. Each choice has
probability \((n-A)!/n!\) in either parity, by the
same completion argument. Thus the joint factorial
moment \(\E\prod_j (N_j)_{m_j}\) is
\(\prod_j j^{-m_j}\), where
\((N)_m=N(N-1)\cdots(N-m+1)\).

In \(X^s\), label the \(s\) choices of a cycle by
\(1,\ldots,s\). Group the labels according to
whether they select the same cycle. A block of \(j\)
labels that selects one cycle of length \(\ell\)
has weight \((\log\ell)^j/\ell\). The factor
\(1/\ell\) belongs to the factorial moment, so it is
used once for the block. Record that the block consumes
\(\ell\) points by multiplying by \(z^\ell\) in the definition of \(F_j(z)\).
The binomial coefficient chooses the other labels of
the block containing label \(1\). For example
\(B_2=F_2+F_1^2\) according to whether two labels
select one cycle or two different cycles. The truncated coefficient
sum \(D_s(p)\) uses only factorial moments for which at least two
points remain unused. It is at most \(\E X^s\), since
the omitted terms of \(X^s\) are nonnegative.

Choose one factor cycle for each coset. Pointwise,
\(X\le\log|C_Q(Y)|+\log2\) for its return. By the
triangle inequality in \(L^s\) and the bound just
obtained in each parity coset, we get \eqref{eq:highmoment}.
\end{proof}

\begin{lemma}[Analytic comparison]\label{lem:analyticmoments}
For every prime \(p\ge10^4\), writing \(\lambda=\log p\), we have
\[
          U_4(p)<24\lambda^5,\qquad L_1(p)>0.45\lambda^2.
\]
\end{lemma}

\begin{proof}
Set \(\lambda=\log p>9\). On the set of
\(\mathcal P_p\)-supported integers give \(d\) probability
\(1/(Z(p)d)\). The prime exponents of \(d\) are independent.
The exponent at prime \(r\) takes value \(a\ge0\) with
probability \((1-1/r)r^{-a}\). Consequently
\(U_s(p)/Z(p)\) is the \(s\)-th moment of \(W=\log d\).
Its moment-generating function is
\[
   \E e^{tW}
      =\prod_{r\le p}\frac{1-r^{-1}}{1-r^{t-1}}
       \qquad (t<1),
\]
where products and sums indexed by \(r\le p\) in this
subsection are over primes. Expanding the logarithms
gives the cumulants, that is, the derivatives at zero
of \(\log\E e^{tW}\),
\[
       \kappa_j=\sum_{r\le p}(\log r)^j
                      \sum_{a\ge1}a^{j-1}r^{-a}.
\]
We bound the summands with \(a=1\) separately from those
with \(a\ge2\). Rosser and Schoenfeld
\cite[(3.24), (3.29), (3.32)]{rosser} give
\[
  \sum_{r\le p}\frac{\log r}{r}<\lambda,\qquad
  \vartheta(t)=\sum_{r\le t}\log r <1.017t,\qquad
  Z(p)<2\lambda
\]
in the ranges used here. For \(2\le j\le4\), take
\(f(t)=(\log t)^{j-1}/t\). Partial summation writes
\(\sum_{r\le p}(\log r)^j/r\) as
\(\vartheta(p)f(p)-\int_1^p\vartheta(t)f'(t)\,dt\).
The derivative is nonnegative up to \(e^{j-1}\).
Dropping that part and using the bound for
\(\vartheta(t)\) on the remaining integral gives
\[
  \sum_{r\le p}\frac{(\log r)^j}{r}
  \le 1.017\left(p f(p)
           -\int_{e^{j-1}}^p t f'(t)\,dt\right)
  =1.017\left(\frac{\lambda^j}{j}
               +\frac{(j-1)^{j-1}}{j}\right).
\]
The last expression follows by integrating by parts
and integrating \(f(t)\).

For the terms with \(a\ge2\) and \(r\le1000\), the
certified bounds for \(j=1,2,3,4\) are \(1,3,10,56\).
For \(r>1000\), the term at \(a=2\) is at most
\(8/r^2\), and the ratio of successive terms is
at most \((3/2)^3/r\). Hence the inner sum is at
most \(9/r^2\). The remaining contribution is
at most \(9\int_{1000}^{\infty}(\log t)^j/t^2\,dt\),
by comparison with the sum over all integers
above \(1000\) of a decreasing function.
To evaluate the integral, put
\(I_j(x)=\int_x^\infty (\log t)^j/t^2\,dt\).
Integration by parts gives
\(I_j(x)=(\log x)^j/x+jI_{j-1}(x)\) with
\(I_0(x)=1/x\). Using \(\log 1000<7\), the
total contributions with \(a\ge2\) are less
than \(2,5,25,150\), respectively.

Combining these estimates at \(\lambda>9\) gives
\[
 \kappa_1<1.25\lambda,\quad
 \kappa_2<0.61\lambda^2,\quad
 \kappa_3<0.40\lambda^3,\quad
 \kappa_4<0.30\lambda^4 .
\]
Differentiating the exponential of the cumulant
generating function four times at zero yields
\[
 \E W^4=\kappa_4+4\kappa_1\kappa_3+3\kappa_2^2
                +6\kappa_1^2\kappa_2+\kappa_1^4
             <12\lambda^4 .
\]
Therefore \(U_4(p)<24\lambda^5\). For the lower
bound, \((\log t)/t\) decreases for \(t\ge3\), so
\[
 L_1(p)\ge\int_3^{p-1}\frac{\log t}{t}\,dt-\log 2
          >\frac{\lambda^2}{2}-3>0.45\lambda^2 .
\]
For the middle inequality one may use
\(\log(p-1)\ge\lambda-2/p\) and \(2\lambda/p<1\)
for \(p\ge10^4\).
\end{proof}

\begin{proposition}[Exclusion of primes at least 53]\label{prop:prime53}
Let \(G\) be a finite anti-homogeneous group of least order
among those isomorphic to neither \(1\) nor \(S_3\).
Let \(p=\max\pi(G)\).
Then \(p<53\).
\end{proposition}

\begin{proof}
Suppose \(p\ge53\).
For \(p\ge137\), Lemma~\ref{lem:rational} implies that
some composition factor of \(G\) is \(A_n\) with \(n\ge p\).
There is a chief factor that is a direct power of this
simple group. Thus some quotient \(Q\) has a normal
subgroup \(N=A_n^h\). For \(53\le p\le131\), take \(Q\)
and \(N\) from Proposition~\ref{prop:homogeneous}, so
that \(h\ge2\) and \(n\ge p\).

Let \(Y\) be uniform in \(Q\). Apply Lemmas~\ref{lem:uppermoments}
and \ref{lem:altmoments} to this quotient.
For the rows with \(s=4\) in the following table we
instead use Jensen's inequality with
\eqref{eq:firstmoment}, including the factor \(3/2\)
in the first row. For \(s=6\) we use
\eqref{eq:highmoment}. The last column is a lower
bound, rounded down, on the ratio of the resulting
lower bound to \(U_s(p)\). Appendix~\ref{sec:loground}
gives the rounding procedure and checks the strict
inequalities.
\begin{center}
\begin{tabular}{@{}lrrr@{}}
\toprule
Prime range & Number of primes & \(s\) & Minimum ratio\\
\midrule
\(53\le p\le131\) & 17 & 4 & \(1.083713\)\\
\(137\le p\le317\) & 34 & 6 & \(1.003880\)\\
\(331\le p<10^4\) & 1163 & 4 & \(1.008604\)\\
\bottomrule
\end{tabular}
\end{center}
Every ratio exceeds \(1\), contradicting \eqref{eq:momentupper}
in these ranges.

If \(p\ge10^4\), Lemma~\ref{lem:analyticmoments} and Jensen's
inequality give
\[
 \E[(\log |C_Q(Y)|)^4] >0.45^4(\log p)^8
       >24(\log p)^5>U_4(p).
\]
The middle strict inequality uses \(\log p>9\) and
\(0.45^4\cdot9^3>24\). This contradicts \eqref{eq:momentupper}
and completes the exclusion.
\end{proof}

\section{The primes 11 and 13}\label{sec:p11p13}

\begin{lemma}[The factors involving 11 or 13]\label{lem:mediumfactors}
Let \(G\) be a finite anti-homogeneous group of least order
among those isomorphic to neither \(1\) nor \(S_3\).
Set \(p=\max\pi(G)\) and assume \(p\in\{11,13\}\).
Put \(R=\Rad(G)\), \(Q=G/R\) and \(N=\Soc(Q)\).
Then \(p\nmid |Q/N|\). Every simple factor of \(N\) with order
divisible by \(p\) is \(A_n\) for \(p\le n<p^+\) and has
\(p\)-valuation \(1\). The number of these factors is \(v_p(|G|)\).
\end{lemma}

\begin{proof}
Use \(M=M_p\) and choose \(g\) with \(d(g)\le M\) by
Lemma~\ref{lem:smallcentralizer}. Write \(g_0=gR\).
Since each \(b_i c_i\ge3\), \eqref{eq:sumcycles}
bounds the number of simple factors by
\(\lfloor M/3\rfloor<2p\).

Suppose that \(p\) divides the order of the factor
permutation image of \(Q\). If no simple factor
has order divisible by \(p\), the contribution
to \(v_p(|Q|)\) comes only from this image.
The degree is less than \(2p\), so this contribution
is \(1\). This contradicts Corollary~\ref{cor:firstpower},
which requires a factor whose order is divisible
by \(p\). If there is such a factor, an orbit of
size at least \(p\) either consists entirely of
factors involving \(p\), or consists of another
type. In the first case the orbit contributes at
least \(p(p-3)>M\) to \eqref{eq:sumcycles}.
In the second case the orbit contributes at least
\(3p\), and a disjoint cycle of factors involving
\(p\) gives an extra multiplier at least \((p-1)/2\).
This again exceeds \(M\). It follows that
\(p\nmid |Q/N|\), as the outer automorphism groups
of the individual factors have no prime divisor \(p\).

Each simple factor whose order is divisible by \(p\)
is \(A_n\) with \(p\le n<p^+\), and has
\(v_p(|A_n|)=1\). The number of such factors is thus
\(h=v_p(|G|)\).
\end{proof}

\begin{proposition}[Exclusion of 11 and 13 as largest primes]\label{prop:prime11}
Let \(G\) be a finite anti-homogeneous group of least order
among those isomorphic to neither \(1\) nor \(S_3\).
Let \(p=\max\pi(G)\).
Then \(p\notin\{11,13\}\).
\end{proposition}

\begin{proof}
Assume \(p\in\{11,13\}\). Put \(R=\Rad(G)\), \(Q=G/R\),
\(N=\Soc(Q)\) and \(h=v_p(|G|)\). By Lemma~\ref{lem:mediumfactors},
exactly \(h\) simple factors of \(N\) have order divisible by \(p\).
Set \(M=M_p\) and choose \(g\in G\) with \(d(g)\le M\) by
Lemma~\ref{lem:smallcentralizer}. Denote its image in \(Q\) by \(g_0\).

\medskip
\noindent\textit{One factor involving the largest prime.}\quad If \(h=1\), Corollary~\ref{cor:firstpower} makes \(Q\)
almost simple. The possibilities for \(n\) are
\(11,12\) when \(p=11\), and \(13,14,15,16\) when
\(p=13\). For \(n=11,12,13\), use \(r=7\) in
Lemma~\ref{lem:markers}. For \(n=15,16\), use
\(r=11\). Both primes are outside \(\pi(R)\).
It remains to consider \(n=14\).

For \(n=14\), apply Lemma~\ref{lem:splits} to cycle type \((13,1)\).
It shows \(A_{14}\) is not rational, so \(Q=S_{14}\).
Take the union of classes in \(S_{14}\) whose
centralizer orders have prime support in \(\{2,3,5\}\).
The preimage in \(G\) has the same probability.
For each selected row the divisibility after
\eqref{eq:fiber} forces \(d(g)\) to have prime
support in \(\{2,3,5\}\), because both \(R\) and
that centralizer have this support.
The row also gives a divisor \(|g_0|\) and
lower bound \(|C_Q(g_0)|\) for \(d(g)\).
Appendix~\ref{sec:fibercert} gives the resulting
comparison. The required mass exceeds \(0.6280\)
and the available mass is below \(0.5147\).

\medskip
\noindent\textit{Several factors involving the largest prime.}\quad Suppose \(h\ge2\). If these factors lay on at least
two cycles of the small-centralizer element \(g_0\),
then \eqref{eq:cycles} would give
\(d(g)\ge(p-1)^2/2\) if a return on those cycles
is odd, or \(d(g)\ge(p-3)^2\) if all those returns
are even. Both bounds exceed \(M\) for
\(p=11,13\). Thus the \(h\) factors are on one
cycle of \(g_0\), so all have the same degree
\(n\) and \(h(n-3)\le M\).

If there are additional factors, their returns
multiply this lower bound by at least \(2\).
The inequality \(2h(n-3)\le M\) allows \(h=2\)
and, additionally, only \((p,n,h)=(13,13,3)\).
For \(p=13\), an additional factor involving \(11\)
would have degree at least \(11\), giving a multiplier
at least \(5\) in \eqref{eq:cycles} and exceeding
\(M\). If there are \(k\) additional factors,
their cycles contribute at least \(3k\) and the
cycle involving \(p\) supplies an extra
multiplier at least \((p-1)/2\). Thus
\(3k(p-1)/2\le M\). In the mixed cases the
total number of factors is consequently at most
\(6\). Neither the additional factors nor their
permutations introduce \(11\) or \(13\).
For \(p=11\), the only relevant one of these
two primes is \(11\).

To test all mixed socles at once, we use a weaker
set of restrictions from the additional cycles.
Replace those cycles by one formal cycle of
length \(1\) with one of the following
triples \((a,b,c)\):
\[
   (2,2,2),\qquad (3,3,2),\qquad
   (3,1,3),\qquad (1,1,4).
\]
If the product of the additional fixed-point
orders is at least \(4\), use the last triple.
It retains only a multiplier \(4\).
Otherwise there is one additional cycle.
If its outer order is nontrivial, choose a prime
\(2\) or \(3\) dividing that order and use the
corresponding first or second triple. The
order and outer order required by the substitute
divide those of the actual cycle, and the
fixed-point multiplier is at least \(2\).
If the return is inner, Lemma~\ref{lem:cycles}
forces its fixed-point order to be \(3\).
The element giving the inner return has order
\(3\), giving the third triple. All substitutions
give conditions implied by \eqref{eq:cycles}.
The upper valuation bounds at primes \(r\ge11\)
can use only the true alternating returns. The
test through \(d=100\) in
Appendix~\ref{sec:algorithm} gives total
available mass less than \(1\).

In the pure case \(N=A_n^h\), we have \(h\le6\).
Thus \(Q/N\) embeds in \(C_2\wr S_h\) and has
prime support in \(\{2,3,5\}\). Try
Lemma~\ref{lem:markers} first, then enumerate
using \eqref{eq:cycles} through \(d=500\).
The only pure socle remaining is \(A_{14}^2\).

\medskip
\noindent\textit{The socle \(A_{14}^2\).}\quad Take a tuple in \(A_{14}^2\) of cycle types \((13,1)\)
and \((11,3)\), of orders \(13\) and \(33\).
Both classes split in \(A_{14}\). By the
split-class test of Lemma~\ref{lem:splits}, a coprime power interchanges
the two halves for each type. The orders are
coprime, so a single exponent for the tuple
can independently interchange either, both or
neither. Rationality in \(Q\) must realize
all four choices by conjugation. The coordinate
orders are different, so such a conjugator must
fix the factors. Its two parity bits must realize
the chosen interchanges. It follows that \(Q\)
contains the whole base \(S_{14}\times S_{14}\).
The element with small centralizer acts as a
single cycle on these two factors, hence
\(Q=S_{14}\wr S_2\).

For uniform \(g_0\in Q\), the factor-preserving
half consists of two independent, uniform elements
\(x,y\in S_{14}\). The centralizer in that half
contains \(C_{S_{14}}(x)\times C_{S_{14}}(y)\).
The event in this half where the product has
order at least \(501\) therefore forces \(d(g)\ge501\).
Its probability is
\[
 \frac12\sum_{\substack{\lambda,\mu\vdash14\\
                       z_\lambda z_\mu\ge501}}
                 \frac1{z_\lambda z_\mu}>0.4572 ,
\]
where \(z_\lambda\) is the symmetric centralizer
of a permutation of type \(\lambda\).
For \(r=7,11,13\) we also have
\(v_r(d(g))\le 2v_r(14!)\), because \(R\) and
\(Q/N\) have no such prime divisors. The
available sum for \(d\ge501\) with these
bounds is less than \(0.3113\), by
Appendix~\ref{sec:fibercert}. This contradiction
finishes the cases \(p=11,13\).
\end{proof}

\section{Almost simple candidates at the prime 7}\label{sec:extensions7}

Write
\[
 L=\PSL_3(4),\qquad U=\PSU_4(3),\qquad
 O=\Omega_8^+(2),\qquad P=\Sp_6(2).
\]
The simple groups with largest prime divisor \(7\) in
Lemma~\ref{lem:rational} are
\begin{equation}\label{eq:seventypes}
          A_7,\ A_8,\ A_9,\ A_{10},\ P,\ O,\ L,\ U.
\end{equation}

\begin{lemma}[Rational almost simple groups with largest prime 7]\label{lem:extensions7}
Let \(Q\) be a finite rational almost simple group with socle
\(S\) in \eqref{eq:seventypes}. Then the possibilities for \(Q\)
are restricted as follows, in Atlas notation.
\begin{center}
\begin{tabular}{@{}ll@{}}
\toprule
Socle \(S\) & Possible \(Q\)\\
\midrule
\(A_n\), \(7\le n\le10\) & \(S_n\)\\
\(P\) & \(P\)\\
\(O\) & \(O,\ O.2,\ O.S_3\)\\
\(L\) & \(L.2_1,\ L.2^2,\ L.D_{12}\)\\
\(U\) & \(U.(2^2)_{122},\ U.(2^2)_{133},\ \Aut(U)\)\\
\bottomrule
\end{tabular}
\end{center}
\end{lemma}

\begin{proof}
Write \(S=\Soc(Q)\) and \(H=Q/S\le\Out(S)\).
For \(z\in S\), the image of \(C_Q(z)\) in \(H\)
is precisely the stabilizer of the \(S\)-class of
\(z\). Indeed, every automorphism in such a coset
takes \(z\) to an \(S\)-conjugate, and an inner
correction then fixes \(z\). Thus
\begin{equation}\label{eq:classstabilizer}
    |C_Q(z)|=|C_S(z)|\,
      |\operatorname{Stab}_{H}([z]_S)|.
\end{equation}
Rationality requires every coprime power of \(z\)
to be fused with \(z\). In particular, if a prime
\(\ell\) divides \(|S|\) exactly once, any two
elements of order \(\ell\) are \(S\)-conjugate to powers
of each other by Sylow's theorem. Hence \(H\) acts
transitively on the \(S\)-classes of order \(\ell\).

For \(S=A_7,A_8,A_9,A_{10}\), use the split types
\((7),(7,1),(5,3,1),(7,3)\), respectively. For each
one, Lemma~\ref{lem:splits}
gives a coprime power interchanging its halves.
The only rational candidate is thus \(S_n\).
For \(S=P\) the outer group is trivial. For \(S=O\)
it is \(S_3\), so the rational outer images up to
conjugacy are \(1,C_2,S_3\).

For \(S=L\), the outer group is
\(\langle r,s\mid r^6=s^2=1,\ srs=r^{-1}\rangle\).
In Atlas notation \(r^3,s,rs\) are involutions
of types \(2_1,2_2,2_3\), respectively.
The actions on the two classes of \(7\)-elements
and of \(5\)-elements are the signs
\[
    f_7(r^i s^j)=i\bmod2,\qquad
    f_5(r^i s^j)=(i+j)\bmod2 .
\]
These signs are read from the class fusions as
described in Appendix~\ref{sec:tablecert}.
Both signs must take the value \(1\) on \(H\).
If the rotations in \(H\) all have even exponent,
any reflections in \(H\) have exponents of one
parity, since the product of two reflections
is a rotation. On those reflections the sign
pair is either always \((0,1)\) or always
\((1,0)\). Thus \(H\) must contain an odd
rotation. Its rotation subgroup is either
\(\langle r^3\rangle\) or \(\langle r\rangle\).
Without reflections this gives \(C_2\) or
\(C_6\), and rationality excludes \(C_6\).
With reflections it gives a Klein four group
or the full outer group, with all the Klein
four possibilities conjugate. Hence the
candidates are \(L.2_1,L.2^2,L.D_{12}\).

For \(S=U\), the outer group is
\(\langle r,s\mid r^4=s^2=1,\ srs=r^{-1}\rangle\),
with \(r^2,s,rs\) of types \(2_1,2_2,2_3\).
The kernel of the action on the pair of
\(7\)-classes is \(\langle r\rangle\).
Consequently \(H\) contains a reflection.
Its rotation subgroup has order \(1,2\) or \(4\),
so \(H\) is a reflection group of order \(2\),
one of the two Klein four groups, or the full
dihedral group. Each reflection extension
has a \(9\)-element whose square is not conjugate
to it. This follows from the table power maps,
and Appendix~\ref{sec:unitary} explains the
calculation. The two Klein four groups give the indicated Atlas
extensions, and the full outer group gives \(\Aut(U)\).
\end{proof}

\section{Largest prime 7 and several socle factors}\label{sec:p7many}

\begin{lemma}[Socle factors at the prime 7]\label{lem:sevenfactors}
Let \(G\) be a finite anti-homogeneous group with \(\max\pi(G)=7\).
Put \(T=O_{\{2,3,5\}}(G)\), \(Q=G/T\) and \(N=\Soc(Q)\).
Then \(\Rad(Q)=1\), each simple factor of \(N\) belongs to
\eqref{eq:seventypes}, and the number \(k\) of simple factors
is \(v_7(|G|)\) with \(1\le k\le6\). Moreover \(7\nmid |Q/N|\).
If \(k=2\), there exists \(g\in G\) with \(d(g)\le21\).
\end{lemma}

\begin{proof}
The radical of the rational group \(Q\) has support in \(\{2,3,5\}\)
by Lemma~\ref{lem:rational}, so \(\Rad(Q)=1\) by the definition
of \(T\). The prime \(7\) survives in \(Q\), so \(N\ne1\). Each simple factor of \(N\)
has order divisible by \(7\) because all factors of any type without
\(7\) would together form a normal \(\{2,3,5\}\)-subgroup.
The possible factors are therefore those in \eqref{eq:seventypes}.
Each has \(7\)-valuation \(1\) and order divisible by \(9\).
Thus \eqref{eq:sumcycles} gives \(d(g)\ge4k\), where \(k\)
is the total number of factors. Lemma~\ref{lem:smallcentralizer}
at \(M_7=24\) shows \(k\le6\). It follows that the factor permutation
group has order prime to \(7\). The individual outer groups
also have order prime to \(7\), so \(v_7(|G|)=k\).
If \(k=2\), the sum over \(\{2,3,5,7\}\)-supported
denominators with \(v_7(d)\le2\) and \(d>21\) is
\(781/784<1\). Hence in this case there is an element with
\(d(g)\le21\).
\end{proof}

\begin{lemma}[The remaining socles with several factors]\label{lem:sevensurvivors}
Let \(G\) be a finite anti-homogeneous group with \(\max\pi(G)=7\).
Put \(T=O_{\{2,3,5\}}(G)\), \(Q=G/T\) and \(N=\Soc(Q)\).
Assume \(k=v_7(|G|)\ge2\). Then \(k\le6\), and \(N\) is
isomorphic to a group in the corresponding row of this table.
\begin{center}
\begin{tabular}{@{}lp{0.7\linewidth}@{}}
\toprule
\(k\) & Socles surviving the test\\
\midrule
\(2\) & \(A_7^2,\ A_8^2,\ A_9^2,\ P^2,\ L^2,\ U^2,\ A_7\times L\)\\
\(3\) & \(A_7^3,\ L^3\)\\
\(4,5,6\) & None\\
\bottomrule
\end{tabular}
\end{center}
\end{lemma}

\begin{proof}
By Lemma~\ref{lem:sevenfactors}, \(N\) has exactly \(k\) factors
from \eqref{eq:seventypes}. For each multiset of \(k\) types from
\eqref{eq:seventypes}, apply the following test. List the
partitions of the multiplicity of each type, since a factor
cycle permutes only factors of one type. Try each possible
return triple on each cycle. For an integer \(d\le125\)
retain it only when \(d\ge4k\) and some configuration
satisfies the order, size and \(7\)-valuation restrictions
of Lemma~\ref{lem:cycles}. Keep all \(d>125\) allowed by
prime support and the global bound \(v_7(d)\le k\).
The resulting reciprocal sum is below \(1\) except for those in the statement, by Appendix~\ref{sec:algorithm}.
Every other multiset contradicts Lemma~\ref{lem:reciprocal} with \(E=G\).
\end{proof}

\begin{lemma}[Excluding alternating powers and the mixed product]\label{lem:sevenalt}
Let \(G\) be a finite anti-homogeneous group with \(\max\pi(G)=7\).
Put \(T=O_{\{2,3,5\}}(G)\), \(Q=G/T\) and \(N=\Soc(Q)\).
Then \(N\) is isomorphic to none of
\[
      A_7^2,\quad A_8^2,\quad A_9^2,\quad A_7^3,\quad A_7\times L.
\]
\end{lemma}

\begin{proof}
By Lemma~\ref{lem:sevenfactors}, \(7\nmid |Q/N|\), and a
socle with two simple factors gives an element of \(G\)
with centralizer order at most \(21\).
For \(g\in G\), write \(g_0=gT\). First suppose that
\(N=A_n^h\) is one of the four alternating powers in the statement.
The group \(Q\) is the full inverse image of its outer
image \(H=Q/N\le C_2\wr S_h\).
An element of this wreath product consists of a permutation
of the factors and a parity bit for each coordinate.
To restrict \(H\) we use two necessary consequences of
rationality.
\begin{enumerate}
  \item The quotient \(H\) is rational.
  \item In each factor, select the two split classes of
  \(7\)-cycles for \(n=7,8\), or of type \((5,3,1)\) for
  \(n=9\). For each tuple of labels chosen from the
  identity and these two classes, \(H\) must take the tuple
  to the one with every nonidentity label exchanged.
\end{enumerate}
The second test comes from applying one coprime power which
exchanges the split classes in every nonidentity coordinate,
as in Lemma~\ref{lem:splits}. The outer action records
exactly the factor permutation and the exchange of each
split pair. Appendix~\ref{sec:outer-cert} gives the
subgroup enumeration.

For each surviving \(H\) we refine the estimate on
\(|C_Q(g_0)|\). Let \(\sigma\) be the factor permutation of
\(g_0\), of order \(t\). Among the elements of \(H\) that
fix every factor, count the parity tuples that are constant
along each cycle of \(\sigma\). On a cycle, a bit \(1\)
is permitted only if the symmetric centralizer of the
return has an odd element. Write \(b_0\) for the resulting
count. To prove this is a centralizer count, choose a
commuting automorphism of the prescribed parity at the
starting factor of each cycle. The condition that it
commutes with \(g_0\) determines the automorphism in every
other coordinate by conjugating and transporting along the
cycle. The final consistency condition is precisely that
the starting choice commutes with the return. Thus each
of the \(b_0\) tuples lifts into the centralizer. The kernel
of the outer map on these lifts is \(C_N(g_0)\). The
permutation image of the centralizer contains
\(\langle\sigma\rangle\), since \(g_0\) commutes with itself.
It follows that
\begin{equation}\label{eq:basebits}
          |C_Q(g_0)|\ge t b_0\prod_i c_i .
\end{equation}

With cutoff \(1200\), \eqref{eq:basebits} and the order
and valuation restrictions immediately exclude
\(A_8^2,A_9^2,A_7^3\). For \(A_7^2\) the two remaining
groups \(H\) are the full \(C_2\wr S_2\) and the
subgroup generated by the simultaneous parity change
\((1,1)\) and the transposition of the two factors.
We use the event \(7\nmid |C_Q(g_0)|\), which forces
\(7\nmid d(g)\) by the divisibility after
\eqref{eq:fiber}. On a coset of \(N\), a return of a
prescribed parity and partition with symmetric
centralizer \(z\) has probability \(2/z\).

For these two \(H\), the centralizer can be computed
exactly. If \(g_0\) fixes the factors, its centralizer
contains a factor interchange precisely when the two
returns have the same symmetric cycle type. Necessity
follows by conjugating the returns. For sufficiency,
choose opposite conjugators between these two
permutations. They have equal parity, which is allowed
in both groups \(H\). The permutation image of the
centralizer then has order \(2\); otherwise it has
order \(1\). If \(g_0\) already interchanges the
factors, its centralizer has permutation image of
order \(2\) because it contains \(g_0\).
In all cases the kernel over the permutation action
has order \(b_0\prod_i c_i\) by the lifting description.
With cutoff \(1000\) the two comparisons are
\[
 \begin{array}{c|cc}
 H & \text{required mass exceeds} & \text{available mass below}\\ \hline
 C_2\wr S_2 & 0.7956 & 0.6973\\
 \langle (1,1),(1\,2)\rangle & 0.7343 & 0.6293 .
 \end{array}
\]
These are contradictions to \eqref{eq:event}.

For \(N=A_7\times L\), take the two projections of \(Q\)
into the individual automorphism groups. They are
rational, being quotients of \(Q\).
They are \(S_7\) and one of
\(L.2_1,L.2^2,L.D_{12}\), by the almost simple
restrictions in Lemma~\ref{lem:extensions7}.
As \(Q\) contains \(A_7\times L\) and surjects to the
second projection, its index in the product of the two
projections is at most \(2\). The centralizer of an
element of \(Q\) is the intersection of its centralizer
in this product with \(Q\), and has index at most \(2\)
in the latter centralizer. In \(S_7\) the minimum
centralizer order is \(6\), by the estimate
\(z\ge n-1\) in Lemma~\ref{lem:cycles}. For \(L.2^2\)
and \(L.D_{12}\), the minimum is at least \(8\) by
the character tables. This gives \(d(g)\ge6\cdot8/2=24\).
For \(L.2_1\), take a \(7\)-cycle in the first factor
and a \(5\)-element in the second. Coprime powers
exchange the respective pairs of classes, and their
orders \(7,5\) let us perform the two exchanges
independently. Hence rationality forces the full outer
product \(C_2\times C_2\), so \(Q\) is the full
product of its projections. The minimum centralizer
order in \(L.2_1\) is \(5\), giving \(d(g)\ge30\).
Both results contradict the existence of a centralizer
of order at most \(21\).
\end{proof}

\begin{lemma}[Excluding the exceptional squares]\label{lem:sevensquares}
Let \(G\) be a finite anti-homogeneous group with \(\max\pi(G)=7\).
Put \(T=O_{\{2,3,5\}}(G)\), \(Q=G/T\) and \(N=\Soc(Q)\).
Then \(N\) is isomorphic to none of \(P^2,L^2,U^2\).
\end{lemma}

\begin{proof}
Suppose \(N\) is one of the three indicated groups.
Lemma~\ref{lem:sevenfactors} gives \(v_7(|G|)=2\) and \(7\nmid |Q/N|\).
For \(g\in G\), write \(g_0=gT\).

For \(P=\Sp_6(2)\), the outer automorphism group is
trivial. Every return on a factor cycle is therefore
an inner automorphism. For uniform \(x\in P\), put
\[
 \beta=\Prob(7\nmid |C_P(x)|)
       =\sum_{\substack{[x]_P\\7\nmid |C_P(x)|}}
                    \frac1{|C_P(x)|}
       =\frac{177737}{207360}.
\]
The final equality is a sum over rows of the table of
\(P\). Given a coset of \(N=P^2\), the returns are
uniform and independent in \(P\). Thus the centralizer
in \(N\) has order prime to \(7\) with probability
\(\beta\) for one cycle and \(\beta^2\) for two.
It follows that the probability is at least \(\beta^2\)
without conditioning. Since \(|T||Q/N|\) has order
prime to \(7\), on this event \(7\nmid d(g)\).
The test on denominators through \(500\) gives
available mass at most \(32983/54000<\beta^2\).

For \(N=L^2,U^2\), first suppose \(Q\) fixes both
factors. The only factor cycle partition is \((1,1)\).
With cutoff \(3000\) and all possible return triples,
the available sums are less than \(0.9790,0.7952\),
respectively. Now suppose \(Q\) interchanges the
factors and enumerate its outer image \(H\) in
\(\Out(L)\wr S_2\) or \(\Out(U)\wr S_2\).
As above, require that \(H\) be rational and
that the orbit of every test tuple contain its
coprime powers. For \(L\) the test labels are
the identity and the two classes of orders \(5\)
and \(7\). For \(U\) use the identity and the
two classes of order \(7\).
Two nonidentity coordinates with the same prime
order must be powered simultaneously, and choices for
distinct prime orders are independent by the Chinese
remainder theorem. There are \(108\) and \(87\)
subgroups satisfying these necessary conditions,
respectively.

Fix one of these subgroups. Each coset of \(N\)
has probability \(1/|H|\) and fixes the factor
permutation and the outer automorphisms at the
coordinates. The returns are independent in their
respective outer cosets. From the table rows we
obtain, for each configuration of returns, its
probability \(w\), a divisor \(a\) of \(d(g)\),
a lower bound \(c\) on \(d(g)\), and an upper
bound \(v\) on \(v_7(d(g))\).
Appendix~\ref{sec:outer-cert} explains how
\(c\) includes the outer part of the centralizer.
For a set \(Y\) of configurations, let \(D(Y)\)
be the union of all denominators compatible with
at least one of them. The event that the
configuration belongs to \(Y\) must satisfy
\[
       \sum_{y\in Y} w(y)\ \le\ \sum_{d\in D(Y)}\frac1d
\]
by \eqref{eq:event}. Each denominator is counted only once, even when
it is compatible with several configurations.
The certificate checks the union through \(500\)
and includes the entire unrestricted tail above
\(500\). It gives a set \(Y\) violating the
inequality for every admissible \(H\). The flow
computation proposes \(Y\), and a comparison in
rational arithmetic proves the violation.
\end{proof}

\begin{lemma}[Excluding the cube of the linear group]\label{lem:sevencube}
Let \(G\) be a finite anti-homogeneous group with \(\max\pi(G)=7\).
Put \(T=O_{\{2,3,5\}}(G)\), \(Q=G/T\) and \(N=\Soc(Q)\).
Then \(N\not\cong L^3\).
\end{lemma}

\begin{proof}
Suppose \(N\cong L^3\). Lemmas~\ref{lem:smallcentralizer}
and \ref{lem:sevenfactors} give \(g\in G\) with \(d(g)\le24\),
as well as \(v_7(|G|)=3\) and \(7\nmid|Q/N|\).
Write \(g_0=gT\).
The return data give \(c_i\ge5\)
for an inner return, and \(b_i=6\) if \(c_i=2\).
Suppose the element with \(d(g)\le24\) fixes
all three factors. If a return has \(c_i=2\),
then \(m\ge6\) and \(\prod c_i\ge 8\).
Otherwise the product is at least \(27\).
Both alternatives exceed \(24\).
For cycle partition \((1,2)\), if either return
has \(c_i=2\), the bound
\(m\prod c_i\) is at least \(36\): an order \(6\)
outer return makes \(m\ge6\), and if both have
\(c_i=2\) then \(m\ge12\). If both \(c_i\ge3\),
the length-two return gives \(m\ge4\) when it is
outer, and contributes \(c_i\ge5\) when it is
inner. The resulting bounds are \(36\) and \(30\).
It follows that the small-centralizer element
acts as a \(3\)-cycle. The permutation image must
be \(S_3\), since it is rational and contains an
element of order three.

We now compare a weighted expectation instead
of a probability. Use weight \(w(d)=1\) by
default, and replace it by the following values:
\[
\begin{array}{c|l}
 w(d) & d\\ \hline
 0 & 15,\ 18,\ 27,\ 45,\ 75,\ 81\\
 1/3 & 24\\
 3/4 & 30\\
 1/2 & 36\\
 4/5 & 40\\
 9/10 & 50,\ 64
\end{array}
\]
For the upper bound, each possible \(G\)-class
contributes \(w(d)/d\). Set its contribution to
zero when \(d\le100\) is excluded by
\eqref{eq:cycles}. For the lower bound, given
an actual return configuration, the weight of
its denominator is at least the minimum of
\(w(d)\) over all compatible denominators.
All \(d>100\) have weight \(1\), so this is
a finite minimum with an additional option \(1\).
The certificate averages over the returns for
each factor cycle partition and takes the
minimum over the possible outer cosets.
The conditional lower bounds for \((1,1,1)\),
\((1,2)\), \((3)\) are \(1,1351/1440,19/40\).
Because the permutation image is \(S_3\), the
probabilities of these partitions are
\(1/6,1/2,1/3\). Consequently the exact lower
and upper bounds are
\[
   \E w(d(g))\ \ge\ 
     \frac16+\frac12\frac{1351}{1440}+\frac13\frac{19}{40}
     =\frac{2287}{2880}
     >\frac{335743469}{444528000}
     \ \ge\ \E w(d(g)).
\]
This contradiction excludes the stated socle.
\end{proof}

\begin{proposition}[Exclusion when 7 divides the order more than once]\label{prop:prime7many}
Let \(G\) be a finite anti-homogeneous group with \(\max\pi(G)=7\).
Then \(v_7(|G|)=1\).
\end{proposition}

\begin{proof}
If \(v_7(|G|)\ge2\), put \(Q=G/O_{\{2,3,5\}}(G)\).
The table in Lemma~\ref{lem:sevensurvivors} lists its possible
socles. Lemmas~\ref{lem:sevenalt}, \ref{lem:sevensquares}
and \ref{lem:sevencube} exclude every entry.
\end{proof}

\section{Largest prime 7 to the first power}\label{sec:p7one}

\begin{lemma}[Coprime lifting of fixed points]\label{lem:fixedlift}
Let \(G\) be finite, and let \(x\in G\) have prime order \(r\).
Let \(K\le G\) be normalized by \(x\), with \(r\nmid|K|\).
If \(D\lhd K\) is normalized by \(x\), the map
\(C_K(x)\to C_{K/D}(x)\) is surjective.
\end{lemma}

\begin{proof}
If \(kD\) is fixed, \(\langle x^k\rangle\) and \(\langle x\rangle\)
are complements to \(D\) in \(D\langle x\rangle\). By
Schur--Zassenhaus they are conjugate by an element of \(D\).
Adjusting \(k\) by this element makes \(k\) centralize \(x\),
since \(x^k\) has the same image as \(x\) modulo \(D\).
\end{proof}

\begin{corollary}[Fixed points on chief factors]\label{cor:fixedproduct}
Let \(G\) be finite, \(R\lhd G\) soluble, and \(x\in G\)
of prime order \(r\nmid|R|\). If \(1=R_0<\cdots<R_a=R\)
is a \(G\)-chief series below \(R\), then
\begin{equation}\label{eq:fixedproduct}
     |C_R(x)|=\prod_{j=1}^a |C_{R_j/R_{j-1}}(x)|.
\end{equation}
On a factor of characteristic \(q\), the corresponding factor
in the product is \(q^{\dim C_{R_j/R_{j-1}}(x)}\).
\end{corollary}

\begin{proof}
Lemma~\ref{lem:fixedlift} gives a surjection
\(C_{R_j}(x)\to C_{R_j/R_{j-1}}(x)\) with kernel \(C_{R_{j-1}}(x)\).
Multiply the orders along the series. Each chief factor in \(R\)
is elementary abelian by solubility, so its fixed-point group
has the asserted order.
\end{proof}

\begin{lemma}[Coprime action on a soluble normal subgroup]\label{lem:hhs}
Let \(G\) be finite and \(R\lhd G\) soluble. Let \(V=A/B\)
be a \(G\)-chief factor with \(B<A\le R\) and of characteristic
\(q\). Let \(J\) be the image of \(G\) on \(V\) and \(T_0\)
the image of \(R\). Suppose \(x\in G\) has odd prime order
\(r\nmid|R|\), that \(C_V(x)=0\), and that either \(r\) is
not a Fermat prime or \(O_2(T_0)=1\). Then the image of \(x\)
centralizes \(T_0\), and \(C_R(x)\) maps onto \(T_0\).
\end{lemma}

\begin{proof}
The module \(V\) is irreducible and faithful
for \(J\). A normal \(q\)-subgroup has
nonzero fixed space in characteristic \(q\),
and normality makes that space \(J\)-invariant.
Therefore \(O_q(T_0)=1\), since it is
normal in \(J\). The soluble group \(T_0\)
has nilpotent Fitting subgroup \(F=F(T_0)\).
For a Sylow subgroup \(D\) of \(F\), \(D\)
is normalized by \(x\) and \(q\nmid |D|\).
Also \(q\ne r\) since \(q\in\pi(R)\).
On restriction to \(D\langle x\rangle\),
the module is semisimple by Maschke's
theorem. The image of \(x\) on each
irreducible summand has order \(r\) and
acts fixed-point-freely.

We use Flavell's form of the
Hall--Higman--Shult theorem \cite[Theorem~A]{flavell}.
If a cyclic group of prime order \(r\) acts
on an \(r'\)-group and is fixed-point-free
on a faithful irreducible module of their
semidirect product, then it centralizes
the \(r'\)-group, except possibly when \(r\)
is a Fermat prime and the commutator is
a nonabelian special \(2\)-group. Apply this
to the faithful image on each summand.
If \(r\) is a Fermat prime under the lemma's
hypotheses, \(O_2(T_0)=1\), so \(D\) has
odd order and the exception cannot occur.
Thus \(x\) centralizes the image of \(D\)
on each summand, and hence centralizes
\(D\). This holds for every Sylow subgroup
of \(F\), so \(x\) centralizes \(F\).

For \(t\in T_0\), conjugation by \(t\) and by
\(t^x\) induces the same action on \(F\)
because \(x\) centralizes \(F\). Hence
\([T_0,x]\le C_{T_0}(F)\le F\), using the
self-centralizing property of the Fitting
subgroup of a finite soluble group.
We obtain \([T_0,x,x]=1\). The coprime
action identity \([T_0,x,x]=[T_0,x]\)
then shows that \(x\) centralizes \(T_0\).
Fixed points lift from this quotient of \(R\) by
Lemma~\ref{lem:fixedlift}. Thus \(C_R(x)\)
maps onto \(T_0\).
\end{proof}

\begin{proposition}[Eliminating 5 from the soluble radical]\label{prop:radicalfive}
Let \(G\) be a finite anti-homogeneous group of least order
among those isomorphic to neither \(1\) nor \(S_3\).
Put \(R=\Rad(G)\) and \(Q=G/R\). If \(Q\cong S_n\) for some
\(7\le n\le10\), or if \(Q\) is isomorphic to one of
\[
        P,\qquad L.2_1,\qquad L.2^2,\qquad L.D_{12},
\]
then \(5\nmid |R|\).
\end{proposition}

\begin{proof}
Choose a \(7\)-element in \(Q\) and lift it
to \(x\) of order \(7\) by Lemma~\ref{lem:hall}.
The listed quotients are almost simple and have \(7\)-valuation
\(1\). By Lemma~\ref{lem:rational} we have \(7\nmid|R|\), so
\(v_7(|G|)=1\) and the hypothesis of the lemma holds.
Then \(C_R(x)\) is a subgroup of a complement
isomorphic to \(1\) or \(S_3\).
If \(5\mid |R|\), choose a chief factor \(V\)
of characteristic \(5\) in \(R\).
Equation~\eqref{eq:fixedproduct} shows that
\(x\) acts fixed-point-freely on \(V\).
Let \(J\) and \(T_0\) be the images of \(G\) and \(R\) on \(V\),
respectively. Lemma~\ref{lem:hhs} applies since \(7\) is not a Fermat prime.
The image of \(x\) in \(J/T_0\) has order \(7\),
because it acts nontrivially on \(V\) and
\(T_0\) has order prime to \(7\).
The kernel of the map \(Q\to J/T_0\) is
therefore trivial. Every nontrivial normal
subgroup of an almost simple group contains
its socle, and the \(7\)-element lies in that
socle. Thus \(J/T_0\cong Q\).

The possible \(T_0\)'s are images of \(C_R(x)\).
When the chosen \(7\)-centralizer in \(Q\)
has order \(7,14,42\), the corresponding
possibilities for \(T_0\) are, respectively,
\[
 \{1,C_2,S_3\},\qquad \{1,C_3\},\qquad \{1\}.
\]
To see this, the quotients of the Hall
complement in Lemma~\ref{lem:hall} have
orders \(1,2,6\), respectively.
Their kernels are \(1\) or \(S_3\), \(C_3\),
and \(1\), respectively. In \(S_n\) the
\(7\)-centralizer has order \(7(n-7)!\).
In \(P\) it has order \(7\), from its table.
For the three extensions of \(L\), the
orders \(7,14,42\) follow from
\eqref{eq:classstabilizer} and the sign \(f_7\).

\medskip
\noindent\textit{The quotients \(S_8,S_9,S_{10}\) and \(P\).}\quad
In \(S_8\), an element of order \(7\) in
\(\GL_3(2)\) permutes the seven nonzero
vectors of \(\mathbb F_2^3\) in one cycle.
In the affine action on the eight vectors,
it normalizes the group of translations
and does not centralize it. For \(S_9\) and
\(S_{10}\) use the same action with the
extra points fixed. The translations are
even permutations, since each nontrivial
translation is four transpositions.
In \(P=\Sp_6(2)\), choose the \(7\)-element
in the Levi subgroup \(\GL_3(2)\) of the
stabilizer of a Lagrangian subspace.
In a symplectic basis it acts on the
unipotent subgroup of order \(2^6\)
by \(X\mapsto A X A^{\mathsf T}\)
on symmetric \(3\)-by-\(3\) matrices,
where \(A\) has order \(7\). It moves
rank-one matrices \(v v^{\mathsf T}\),
so its action is nontrivial.

In each case we obtain a \(2\)-subgroup
of \(Q\) normalized but not centralized
by the \(7\)-element. There is an
\(x\)-invariant \(2\)-subgroup of \(J\)
mapping onto it. If \(T_0\) is a
\(2\)-group, the whole preimage works.
If \(T_0=C_3\), its conjugation action
factors through \(J/T_0\) and maps into
\(\Aut(C_3)=C_2\). The translation subgroup
lies in \(A_n=S_n'\), so its preimage
centralizes \(T_0\). This preimage is a
direct product of its central Hall subgroup
\(C_3\) and a unique Sylow \(2\)-subgroup.
If \(T_0=S_3\), the identity
\(J=T_0\times C_J(T_0)\) follows because
\(S_3\) is centerless and every automorphism
of \(S_3\) is inner. We take the lift in
\(C_J(T_0)\). In every case the lifted
action is nontrivial because it is so
in the quotient. Restricting \(V\) to
this \(2\)-subgroup and \(x\), and applying
Flavell's theorem to the irreducible
summands as in Lemma~\ref{lem:hhs},
contradicts this nontrivial action.

\medskip
\noindent\textit{The three extensions of \(L\).}\quad
In \(L\) choose \(E_0\cong C_3^2\).
For example, in \(\mathrm{SL}_3(4)\)
take a diagonal matrix with diagonal
\(1,\omega,\omega^2\), where \(\omega\)
has order \(3\), and the permutation
matrix of a \(3\)-cycle. Their commutator
is scalar, and their images generate
\(C_3^2\). The table of \(L\) has one
class of elements of order \(3\), with
centralizer order \(9\).

Let \(z\in J\) have \(3\)-power order and
map to a nonidentity element of \(E_0\).
We claim that \(C_J(z)\) has no element of
order \(4\). For \(Q=L.2^2,L.D_{12}\),
\(T_0\) has odd order. A \(2\)-subgroup
of \(C_J(z)\) injects into \(Q\), and
then into \(Q/L\), because the inner
centralizer has order \(9\).
The outer groups in these cases have
no element of order \(4\).

For \(Q=L.2_1\), \(|T_0|_2\le2\) and
\(|C_Q(zT_0)|_2\le2\), so \(|C_J(z)|_2\le4\).
If \(c\in C_J(z)\) has order \(4\),
then \(\langle c\rangle\) is a Sylow
\(2\)-subgroup of \(C_J(z)\).
The product \(zc\) has commuting
coprime parts. Rationality of \(J\)
gives a conjugator fixing \(z\) and
taking \(c\) to \(c^{-1}\), by taking
a power congruent to \(1\) modulo
\(|z|\) and to \(-1\) modulo \(4\).
This would induce an automorphism of
order \(2\) from the normalizer of
\(\langle c\rangle\) inside \(C_J(z)\).
But its automizer has odd order, as
the normalizer quotient by the
centralizer is a quotient of the
normalizer modulo its Sylow \(2\)-subgroup
\(\langle c\rangle\). This proves the claim.

On the other hand, if this \(z\) fixes a
nonzero \(v\in V\), it forces an element
of order \(4\) in \(C_J(z)\). To see this,
let \(\widetilde G\) be the quotient of
\(G\) in which \(V\) is a normal subgroup.
The map \(\widetilde G\to J\) has a
\(3\)-element lift \(\widetilde z\) of
\(z\), obtained by taking the \(3\)-part of
any lift. By the action, \(\widetilde z\)
commutes with \(v\). An exponent congruent
to \(2\) modulo \(5\) and \(1\) modulo
\(|\widetilde z|\) sends \(v\widetilde z\)
to \((2v)\widetilde z\). This is a coprime
power, so rationality gives a conjugator
centralizing \(\widetilde z\) and taking
\(v\) to \(2v\). Its image in \(J\) lies in
\(C_J(z)\) and acts on \(\mathbb F_5v\)
by a scalar of order \(4\).
Taking a power of this element gives
an element of order \(4\), contradicting
the claim.

It remains to find such a \(z\) with fixed
vector. If \(T_0=1,C_2\), or \(S_3\),
the preimage of \(E_0\) contains an
isomorphic copy of \(E_0\), by coprime
splitting for \(C_2\) or the direct
product for \(S_3\). Over an algebraic
closure in characteristic \(5\), the
action of that group decomposes into
linear characters. Each character of
\(C_3^2\) has nontrivial kernel. Choose
a nonidentity element in the kernel
of one constituent.

If \(T_0=C_3\), the preimage \(E\)
of \(E_0\) is a central extension by
\(C_3\). Its action on \(T_0\) is
trivial because \(E\) is a \(3\)-group
and \(\Aut(C_3)=C_2\). Hence
commutators are central of exponent
dividing \(3\), and cubing is a
homomorphism \(E\to T_0\). Its kernel
has order at least \(9\) and contains
\(T_0\). An element outside \(T_0\)
in this kernel together with \(T_0\)
gives a subgroup \(C_3^2\).
Choose a constituent of this subgroup
that is nontrivial on \(T_0\), which
exists by faithfulness. The kernel of
that character is a line outside
\(T_0\). An element on it has a fixed
vector and maps nontrivially to \(E_0\).
In both cases a nonzero fixed space
over the algebraic closure implies
one over \(\mathbb F_5\), since
extending scalars preserves the rank
of \(z-1\). This is the desired
contradiction.

\medskip
\noindent\textit{The quotient \(S_7\).}\quad
Here \(T_0\) is \(1,C_2\), or \(S_3\).
The first case gives \(J=S_7\), and the
last case gives \(J=S_7\times S_3\)
by completeness of \(S_3\).
If \(T_0=C_2\), it is central in \(J\).
If the restriction of the extension
over \(A_7\) is nonsplit, its inverse
image is perfect. Indeed, the derived
subgroup surjects onto \(A_7\), and
if proper would give a complement
to the central kernel. By
\cite[Lemmas~10.5--10.6]{guo} this
makes \(J\) one of the two Schur
double covers of \(S_7\), neither of
which is rational. If the restriction
splits, its perfect \(A_7\)-factor is
normal in \(J\), and the quotient by
that factor is cyclic of order \(4\)
or \(C_2^2\). Rationality excludes
the cyclic quotient. In the other
case a lift of a transposition squares
into both the perfect factor and
\(T_0\), so is an involution. Together
with the perfect factor it gives a
complement, and \(J=S_7\times C_2\).

For each remaining \(J\) every
irreducible \(\mathbb F_5 J\)-module
has a nondegenerate invariant symmetric
form. For a symmetric group the
simple modules in odd characteristic
are obtained from the invariant
symmetric Specht forms by quotienting
their radicals \cite{james}. They are
absolutely irreducible over the prime
field. The direct-product cases use
the tensor products of these forms
and of the forms for \(C_2\).
In particular, take such a form \(B\)
on \(V\). In the rational quotient
\(\widetilde G\) containing \(V\) as
a normal subgroup, any \(v\ne0\) in
\(V\) is conjugate to \(2v\), since
it has order \(5\). The action
preserves \(B\), so
\(B(v,v)=B(2v,2v)=4B(v,v)\).
Thus \(B(v,v)=0\) for all \(v\), and
polarization in characteristic \(5\)
gives \(B=0\), a contradiction.

We have proved \(5\nmid |R|\).
\end{proof}

\begin{proposition}[Excluding the quotient S7]\label{prop:s7}
Let \(G\) be a finite anti-homogeneous group of least order
among those isomorphic to neither \(1\) nor \(S_3\).
Put \(R=\Rad(G)\). If \(\pi(R)\subseteq\{2,3\}\), then
\(G/R\not\cong S_7\).
\end{proposition}

\begin{proof}
Suppose \(G/R\cong S_7\). A \(7\)-cycle has centralizer \(C_7\),
and a \(5\)-cycle has centralizer \(C_5\times S_2\).
Since \(5,7\notin\pi(R)\), Lemma~\ref{lem:hall} gives lifts \(x,y\)
of orders \(7,5\), respectively, with
\[
        C_R(x)\cong 1\ \text{or}\ S_3,\qquad
        C_R(y)\cong C_3 .
\]

\medskip
\noindent\textit{The fixed spaces in characteristic 3.}\quad
On a \(G\)-chief factor of \(R\) in
characteristic \(3\), the nontrivial
irreducible constituents for
\(\langle x\rangle\) have degree
\(\ord_7(3)=6\), and those for
\(\langle y\rangle\) have degree
\(\ord_5(3)=4\). Indeed, these
degrees are the lengths of
Frobenius orbits on the nonidentity
\(7\)-th and \(5\)-th roots of
unity. Thus each fixed-space
dimension is congruent modulo
\(2\) to the dimension of the
chief factor. By
\eqref{eq:fixedproduct}, the sums
of these fixed dimensions are
\(v_3(|C_R(x)|)\) and
\(v_3(|C_R(y)|)\), which are
therefore congruent modulo \(2\).
The second sum is \(1\) and the
first is at most \(1\), so
\(C_R(x)\cong S_3\).

\medskip
\noindent\textit{A normal Sylow 3-subgroup of the radical.}\quad
On a chief factor of characteristic
\(2\), \(y\) is fixed-point-free by
\eqref{eq:fixedproduct}. The image
\(T_0\) of \(R\) on that factor has \(O_2(T_0)=1\)
by irreducibility of the action.
Lemma~\ref{lem:hhs} makes \(T_0\)
an image of \(C_R(y)\cong C_3\).
If \(T_0=C_3\), then \(x\) centralizes
it, since \(7\nmid|\Aut(C_3)|\).
Fixed-point lifting would make it
an image of \(C_R(x)\cong S_3\).
There is no such quotient of
\(S_3\), so \(T_0=1\).
Hence \(R\) centralizes all its
\(G\)-chief factors of characteristic \(2\).

It follows that \(R\) has a normal
Sylow \(3\)-subgroup. To check this,
induct on the series length. Let
\(A\) be the bottom factor and take
the inverse image \(K\) of the
normal Sylow \(3\)-subgroup in
\(R/A\). If \(A\) is a \(3\)-group,
then \(K\) is the desired normal
Sylow \(3\)-subgroup. If \(A\)
is a \(2\)-group, it is central
in \(R\). It is then a central
Hall subgroup of \(K\), whose
Sylow \(3\)-complement is unique
and therefore normal in \(R\).

\medskip
\noindent\textit{The common fixed-line factor.}\quad
By \eqref{eq:fixedproduct}, \(x\)
has a fixed space of dimension \(1\)
on exactly one characteristic-\(3\)
chief factor \(V\) and no nonzero
fixed vectors on the other such
factors. The parity calculation
forces the same choice for \(y\),
since it also has total fixed
dimension \(1\). The two fixed-space
congruences give \(\dim V\equiv1
\pmod{12}\).

Let \(J,T_0\) be the images of \(G,R\) on \(V\), respectively. The
normal Sylow \(3\)-subgroup of \(R\)
acts trivially on \(V\), so \(T_0\)
is a \(2\)-group. It is nontrivial.
Indeed, the unique order-\(3\)
subgroup of \(C_R(x)\cong S_3\)
maps onto the fixed line on \(V\).
This follows from coprime lifting
onto that line and the fact that
there is just one order-\(3\)
subgroup in \(C_R(x)\).
An involution of \(C_R(x)\) inverts
that subgroup and hence acts
nontrivially on \(V\).

\medskip
\noindent\textit{The action on weight spaces.}\quad
By Clifford theory the irreducible
constituents on restriction to
\(T_0\lhd J\) have equal dimension.
They are semisimple since \(T_0\)
has order prime to \(3\). A simple
\(\mathbb F_3 T_0\)-module has
dimension a power of \(2\).
Over a splitting field, the
irreducible degrees divide
\(|T_0|\). Over \(\mathbb F_3\)
the degree is multiplied by the
length of the Frobenius orbit of
the constituents, which divides
the degree of the field obtained
by adjoining roots of unity of
\(2\)-power order. This degree
is a power of \(2\), because the
units modulo a \(2\)-power form
a \(2\)-group. As \(\dim V\) is
odd and the constituents all have
equal degree, they are all
one-dimensional. Consequently
\(V\) decomposes as the direct
sum of weight spaces for
\(T_0\), each consisting of the
vectors on which \(T_0\) acts by
one specified character. The
weight spaces have equal dimension
and are permuted transitively by
\(J\).

If there is only one weight space,
\(T_0\) is a nontrivial scalar
subgroup over \(\mathbb F_3\),
so \(T_0=C_2\). It is centralized
by \(y\), and coprime lifting
would make it an image of \(C_R(y)
\cong C_3\), which is impossible.

Suppose then that there is more
than one weight space. The
permutation action factors through
\(G/R=S_7\), because \(T_0\) acts
by scalars on each weight space.
It has odd degree: the number of
spaces times their common dimension
is the odd integer \(\dim V\).
A nontrivial kernel in \(S_7\)
would contain \(A_7\); an action
factoring through \(C_2\) has no
nontrivial transitive action of odd
degree. Thus the \(S_7\)-action
on the weight spaces is faithful.

An orbit of \(x\) of length \(7\)
on the weight spaces contributes
their common dimension to the
\(x\)-fixed space. A vector at the
first space determines a fixed
vector over the orbit by
transport, and \(x^7=1\) gives
consistency on return. Since \(x\)
acts nontrivially by faithfulness
and \(\dim C_V(x)=1\), the spaces
are lines and there is just one
such \(7\)-orbit. The same argument
for \(y\) gives just one \(5\)-orbit.
The degree is now \(\dim V\equiv1
\pmod{12}\) and is at least \(7\),
so is at least \(13\).

\medskip
\noindent\textit{Primitivity and Jordan's theorem.}\quad
Any nontrivial block system for
this action would have blocks of
size at least two. If the single
\(7\)-cycle of \(x\) moved a block,
it would move seven blocks and
hence at least fourteen points.
Thus \(x\) fixes each block
setwise. Its normal closure is
\(A_7\), so the block action would
factor through \(C_2\). The
number of blocks is odd and the
action on them is transitive,
forcing just one block.
Therefore the action is primitive.
Jordan's theorem \cite{jordan}
says that a primitive group of
degree \(m\) containing a prime
cycle of length at most \(m-3\)
contains \(A_m\).
Apply it to the \(5\)-cycle of
\(y\) with \(m=\dim V\ge13\).
The resulting alternating group
cannot be contained in an image
of \(S_7\). This final contradiction
excludes \(Q=S_7\).
\end{proof}

\begin{proposition}[Exclusion when 7 divides the order once]\label{prop:prime7one}
Let \(G\) be a finite anti-homogeneous group of least order
among those isomorphic to neither \(1\) nor \(S_3\).
If \(\max\pi(G)=7\), then \(v_7(|G|)\ne1\).
\end{proposition}

\begin{proof}
Suppose \(\max\pi(G)=7\) and \(v_7(|G|)=1\). Put
\(R=\Rad(G)\), \(Q=G/R\) and \(S=\Soc(Q)\).
By Corollary~\ref{cor:firstpower}, \(Q\) is almost simple
and \(7\mid |S|\). By Lemma~\ref{lem:rational}, \(Q\) is rational,
\(\pi(R)\subseteq\{2,3,5\}\), and \(S\) occurs in
\eqref{eq:seventypes}. The candidate list is therefore the
one in Lemma~\ref{lem:extensions7}.

If \(S=U\) and \(Q=\Aut(U)\), the
stabilizer of an inner \(7\)-class has order \(4\)
and the inner centralizer has order \(7\).
By \eqref{eq:classstabilizer} the centralizer
has order \(28\). For an element \(x_0\) of order \(7\) in this class,
\(C_Q(x_0)/\langle x_0\rangle\) would have order \(4\).
The prime \(7\) is coprime to \(|R|\) and occurs to the first
power in \(|Q|\), so this contradicts Lemma~\ref{lem:hall}.

For each remaining candidate with socle \(O\) or \(U\),
consider the classes whose centralizer orders
have prime support in \(\{2,3,5\}\). The preimages
have denominators supported on the same primes
because \(\pi(R)\subseteq\{2,3,5\}\). Applying
\eqref{eq:fiber} and \eqref{eq:event} gives the
strictly incompatible bounds in
Appendix~\ref{sec:fibercert}. We can therefore
assume the socle is alternating, \(P\), or \(L\).

Proposition~\ref{prop:radicalfive} now gives \(5\nmid |R|\).
For \(Q=S_8,S_{10},P,L.2_1,L.2^2,L.D_{12}\),
the comparisons of fibers with prime
support \(\{2,3\}\) in
Appendix~\ref{sec:fibercert} now apply.
For \(Q=S_9\), a \(5\)-cycle has
centralizer \(C_5\times S_4\).
Lemma~\ref{lem:hall} would make the
\(S_4\) factor a quotient of \(1\) or
\(S_3\), which is impossible. The remaining candidate \(Q=S_7\)
contradicts Proposition~\ref{prop:s7}.
\end{proof}

\section{Proof of the main theorem}\label{sec:mainproof}

\begin{proof}[Proof of Theorem~\ref{thm:main}]
The class sizes of \(S_3\) are \(1,2,3\), and the trivial group
has a single class. Suppose there is a further example and let
\(G\) be a finite anti-homogeneous group of least order among
those isomorphic to neither \(1\) nor \(S_3\).
Put \(p=\max\pi(G)\). The theorem of Zhou and Gorshkov \cite{zhou}
for \(\{2,3,5\}\)-groups gives \(p\ge7\).

Propositions~\ref{prop:prime17} and \ref{prop:prime53} exclude
\(p\ge17\), since there is no prime strictly between \(47\) and \(53\).
Proposition~\ref{prop:prime11} excludes \(p=11,13\).
Thus \(p=7\). Proposition~\ref{prop:prime7many} gives
\(v_7(|G|)=1\), which contradicts Proposition~\ref{prop:prime7one}.
\end{proof}

\section{AI assistance and mathematical verification}\label{sec:ai-verification}

\subsection{Role of ChatGPT}

The initial proof and the initial implementation of the companion
program were generated by ChatGPT (OpenAI) in an interactive research
dialogue with the author. The assistance concerned mathematical
reasoning, including the reduction to centralizer orders and the
construction of finite tests from the necessary conditions on those
orders. ChatGPT was also used to check intermediate calculations,
to develop the second implementation in GAP, and to reorganize the
proof into statements with explicit hypotheses and a separate
proof of Theorem~\ref{thm:main}.

\subsection{Verification of the finite comparisons}

For each computational case the group-theoretic argument first
specifies the possible quotient, a set of events or configurations,
and necessary restrictions on the associated centralizer orders.
For example, Lemma~\ref{lem:fibers} gives an order divisor, a lower
bound, and a prime-support restriction for the orders above a
quotient class. Lemma~\ref{lem:reciprocal} then gives the upper
bound on the probability for a selected set of classes or
configurations.

The companion program enumerates these cases and checks the
stated inequalities using integers and rational numbers. The
logarithmic comparisons use rational enclosures explained in
Appendix~\ref{sec:loground}. For the cases involving a flow
computation, floating-point arithmetic selects a set of
configurations. The probability of that set and the sum over its
compatible denominators are then compared exactly, as explained
in Appendix~\ref{sec:outer-cert}.

The source archive contains both programs. The Node.js program
uses the class data from CTblLib \cite{ctbllib}. The GAP program
reconstructs the rows by computing conjugacy classes in
permutation groups and independently enumerates the admissible
outer subgroups for \(L^2\) and \(U^2\). The combined run checks
agreement of the two sets of inputs and verifies the finite
inequalities. Appendix~\ref{sec:certificate} gives the commands
and the mathematical justification for the tests.

\subsection{An exact check for the quotient \texorpdfstring{\(S_8\)}{S8}}\label{sec:s8example}

Consider a finite anti-homogeneous group \(G\) with radical
\(R=\Rad(G)\) such that \(\pi(R)\subseteq\{2,3\}\) and
\(Q=G/R\cong S_8\).
Let \(E\subseteq Q\) consist of the classes whose centralizer
orders are supported on \(\{2,3\}\). For a cycle partition with
\(m_j\) parts of size \(j\), the centralizer order is
\(\prod_j j^{m_j}m_j!\). Applying this formula to the partitions
of \(8\) gives the following multiplicities among the classes
selected for \(E\).
\begin{center}
\begin{tabular}{@{}lrrrrrrrrr@{}}
\toprule
Centralizer order & 8 & 12 & 16 & 24 & 32 & 36 & 96 & 192 & 384\\
Number of classes & 1 & 3 & 1 & 1 & 2 & 3 & 2 & 1 & 1\\
\bottomrule
\end{tabular}
\end{center}
Consequently \(\Prob_Q(E)=251/384\), the sum of the
listed multiplicities divided by their centralizer orders.

Lemma~\ref{lem:fibers} shows that above \(E\) the denominator
has the form \(d=2^i3^j\) with \(i,j\ge0\). To bound its
reciprocal sum above, we retain every such \(d\) with \(a\mid d\)
and \(d\ge C\) for at least one selected row, where \(a\) is
the element order and \(C\) the centralizer order of that row.
The partition \((8)\) contributes \(i\ge3\) with any \(j\).
The partition \((6,2)\) has order \(6\) and
centralizer order \(12\). It permits \(i=1,\ j\ge2\) and
\(i=2,\ j\ge1\). These cover all possibilities with \(i=1\)
or \(i=2\), since the least centralizer order in the table
is \(8\). For \(i=0\), the only selected class of odd order
has partition \((3,3,1,1)\) with centralizer order \(36\).
It permits \(j\ge4\). Adding the four disjoint geometric
sums and using Lemma~\ref{lem:reciprocal}, we obtain
\[
  \Prob_G(gR\in E)
  \ \le\ \frac{3}{8}+\frac{1}{12}+\frac{1}{8}+\frac{1}{54}
  \ =\ \frac{65}{108}
  \ <\ \frac{251}{384}.
\]
The preimage of \(E\) has probability \(\Prob_Q(E)\).
This is the contradiction recorded in the \(S_8\) row of
Appendix~\ref{sec:fibercert}.

\appendix
\section{Finite verification}\label{sec:certificate}

The companion file \certificatefile\ contains the finite
tests and uses the Node.js standard library. Run the
finite tests with
\begin{verbatim}
node verifica_Kourovka_16_3.js
\end{verbatim}
To regenerate and compare the exceptional class data and
the outer subgroup lists, run
\begin{verbatim}
gap -q -b --quitonbreak regenerate_inputs.g > gap_inputs.txt
node verifica_Kourovka_16_3.js --audit-gap gap_inputs.txt
\end{verbatim}
Both runs stop with an error on a failed check. The combined
run was tested with GAP \(4.12.1\) \cite{gap} and Node.js
\(24.22.3\). The SHA-256 digests of the Node.js and GAP
programs, in that order, are
\begin{center}
\small
\texttt{6b9d75af62b5746a2b3fbad28e98013867940e84b14dd7675f70dc7327bac10d}\\
\texttt{8c55ec8df2fe5e081586a01e1271a04b5cd7fabff377305df2c00c63e2bd0323}
\end{center}
Reciprocal sums, weights and logarithmic comparisons use
integer or rational arithmetic. For the two square socles in
Section~\ref{sec:p7many}, a flow computation selects a set of
configurations and an exact inequality verifies the selection.

\subsection{Enumerating compatible denominators}\label{sec:algorithm}

For a partition \(\lambda=(1^{m_1}2^{m_2}\cdots)\)
of \(n\), let \(z_\lambda=\prod_j j^{m_j}m_j!\).
The return triple is
\[
 a=\lcm\{j:m_j>0\},\qquad
 b=1+\bigl((n-\textstyle\sum_j m_j)\bmod 2\bigr),
 \qquad c=z_\lambda/\varepsilon_\lambda ,
\]
where \(\varepsilon_\lambda=1\) for distinct odd parts
and \(2\) otherwise. The centralizer is entirely
even precisely in the distinct-odd-parts case.
Thus \(c\) is the centralizer order in \(A_n\).
The symmetric class has probability \(1/z_\lambda\)
in \(S_n\). In the parity coset containing it, its
probability is \(2/z_\lambda\), including both
halves if it splits in \(A_n\).

For example, take a cycle of length \(2\) on
two \(A_8\)-factors and a return of type
\((7,1)\). The triple is \((7,1,7)\).
The order on the cycle is \(14\) and the
centralizer lower bound from \eqref{eq:cycles}
is \(2\cdot7=14\). If \(7\nmid |T||Q/N|\),
the local valuation bound is \(v_7(d)\le1\).
Thus the test on this configuration accepts
\(d=14\) and \(d=28\), rejects \(21\)
by divisibility and rejects \(98\) by valuation.
To reject one of these denominators from the
sum, it must fail for \emph{every} configuration
allowed in that case.

The general enumeration has the following steps.
\begin{enumerate}
\item Fix the prime support \(\mathcal P\), global
exponent bounds \(e\), and a cutoff \(K\).
Start with \(Z(\mathcal P,e)\), which includes
all denominators above \(K\) allowed by these bounds.
\item For each \(d\le K\) in \(\mathcal D(\mathcal P,e)\),
enumerate the factor cycle partitions by simple type.
For a cycle of each partition use the return triples
for that type. In an event test only enumerate the
configurations belonging to the event.
\item Retain \(d\) if some configuration satisfies
\[
 \lcm_i(\ell_i a_i)\mid d,\qquad
 d\ge\lcm_i(\ell_i b_i)\prod_i c_i,\qquad
 v_r(d)\le\sum_i v_r(c_i)
\]
at every prime \(r\) for which the local valuation
bound applies. Additional necessary conditions
from the case at hand may also be applied.
If no configuration works, subtract \(1/d\).
\end{enumerate}
Each subtraction removes a denominator already
proved unavailable. The remaining sum is an upper
bound even if its tail includes denominators that
could be ruled out by more tests. When this bound
is below \(1\) for the whole group, it contradicts
the class equation.

For the tail test \eqref{eq:tail}, the only
condition is \(d>M\), so subtract every
\(\mathcal P_p\)-supported \(d\le M\).
For every prime \(17\le p\le131\) and every \(p\le n<p^+\),
the same prime enumeration verifies that some prime \(r\)
satisfies \(n/2<r\le n-4\), as used in Proposition~\ref{prop:homogeneous}.
For \(17\le p\le47\), first use
Lemma~\ref{lem:markers} with available primes above
\(B\). In the other pairs \((n,h)\), the functions
\texttt{lowRows} and \texttt{checkExact} use the
single-cycle restriction through
\(d=(p-1)^2/2-1\). The first test uses only
\(h\mid d\) and \(d\ge h(n-3)\). The next
requires a return with \(a\mid d/h\),
\(bc\le d/h\) and the local valuation restrictions.
Finally \texttt{generalLow} uses all partitions
of \(h\) through \(d=300\). The numbers of pairs,
including those settled by
Lemma~\ref{lem:markers}, are
\begin{center}
\begin{tabular}{@{}lrrrrrrrrr@{}}
\toprule
\(p\) & 17 & 19 & 23 & 29 & 31 & 37 & 41 & 43 & 47\\
Pairs & 11 & 26 & 43 & 16 & 58 & 42 & 24 & 57 & 95\\
\bottomrule
\end{tabular}
\end{center}

For \(p=11,13\), the mixed test
\texttt{mixedAlternatingBound} uses cutoff \(100\)
and appends a length-one cycle with one of the
four triples of Section~\ref{sec:p11p13}.
The pure test uses cutoff \(500\), the local
valuations at \(r>5\), and \(d\ge h(n-3)\).
At \(p=7\), use \(e_7=k\) for a socle with \(k\)
factors. The first test in
Section~\ref{sec:p7many} uses cutoff \(125\)
and the additional bound \(d\ge4k\).
The later tests use the cutoffs specified
in that section. All the global sums with
bounded valuations are products of the
corresponding finite or infinite geometric
series.

\subsection{Table data and return probabilities}\label{sec:tablecert}

The exceptional data come from CTblLib~1.3.11
\cite{ctbllib} with the Atlas naming conventions
\cite{atlas}. Here is the correspondence between
the program keys and the table identifiers.
\begin{center}
\small
\begin{tabular}{@{}ll@{\qquad}ll@{}}
\toprule
Key & Table identifier & Key & Table identifier\\
\midrule
\texttt{L} & \texttt{L3(4)} & \texttt{U} & \texttt{U4(3)}\\
\texttt{L2a} & \texttt{L3(4).2\_1} & \texttt{U2a} & \texttt{U4(3).2\_1}\\
\texttt{L2b} & \texttt{L3(4).2\_2} & \texttt{U2b} & \texttt{U4(3).2\_2}\\
\texttt{L2c} & \texttt{L3(4).2\_3} & \texttt{U2c} & \texttt{U4(3).2\_3}\\
\texttt{L3} & \texttt{L3(4).3} & \texttt{U4} & \texttt{U4(3).4}\\
\texttt{L6} & \texttt{L3(4).6} & \texttt{U22a} & \verb|U4(3).(2^2)_{122}|\\
\texttt{L22} & \verb|L3(4).2^2| & \texttt{U22c} & \verb|U4(3).(2^2)_{133}|\\
\texttt{L.D12} & \texttt{L3(4).D12} & \texttt{Sp} & \texttt{S6(2)}\\
\texttt{O} & \texttt{O8+(2)} & \texttt{O3} & \texttt{O8+(2).3}\\
\texttt{O2} & \texttt{O8+(2).2} & \texttt{OS3} & \texttt{O8+(2).3.2}\\
\bottomrule
\end{tabular}
\end{center}

An exceptional return \(\alpha\) in
\(\Aut(S)\) has outer image of some order \(b\).
Let \(K\) be the full inverse image in
\(\Aut(S)\) of the cyclic subgroup generated
by that image. The table of \(K\) gives
the order \(a=|\alpha|\) and
\(C=|C_K(\alpha)|\) using
\texttt{OrdersClassRepresentatives} and
\texttt{SizesCentralizers}. The class fusion
from \(S\) to \(K\) identifies the inner rows.
For a row of \(K\), its outer order is the
smallest positive divisor of \(|K:S|\) whose
power map takes the row to an inner row.
Keep the rows with outer order \(b\).
Since the centralizer of such an \(\alpha\)
maps onto \(K/S=\langle\alpha S\rangle\), its
centralizer in \(S\) has order \(c=C/b\).

The desired return distribution is on one
specified generator coset of \(S\) in \(K\).
There are \(\varphi(b)\) such cosets. Each
has size \(|S|\), and a selected class of
\(K\) has size \(b|S|/C=|S|/c\). Thus its
probability in the union of the generator
cosets is \(1/(\varphi(b)c)\).
The distribution of \((a,c)\) is the same
in each generator coset. To see this, choose
a power sending one generator to another
in \(K/S\), and lift its exponent to a unit
modulo \(|K|\). The corresponding power map
is a bijection of the cosets, preserving both
orders \(a\) and centralizers \(c\).
Consequently the weights
\[
                         \frac1{\varphi(b)c}
\]
on the selected rows give the distribution
in a specified coset. Repeated rows contribute
with their multiplicity. Conjugate cyclic
outer subgroups give the same data.

The class actions used to select possible
outer images are also read from the fusion
and power maps. For example, for a pair of
\(S\)-classes of one prime order, the
corresponding involutory extension exchanges
the pair exactly when the two classes fuse in
its table. Computing this for \(r^3,s,rs\)
gives the signs for \(L\) in
Section~\ref{sec:extensions7}. The analogous
test gives the sign for \(U\).

\medskip
\noindent\textit{Regenerating the exceptional data.}\quad
The file \gapfile\ computes the classes in explicit permutation
groups. For \(L\) it uses the action on the points and lines of
the projective plane over \(\mathbb F_4\), with the diagonal,
field and inverse-transpose automorphisms. For \(U\) it uses
the action on the \(280\) isotropic projective points of the
unitary space over \(\mathbb F_9\), with the projective unitary
group and the coordinate Frobenius automorphism. For \(O\) it
uses the simple root generators of type \(D_4\) and the action
on three coset spaces of degree \(135\) permuted by the diagram
automorphisms \cite{carter}. For \(P\) it uses the action on the
\(63\) nonzero vectors of the symplectic space over \(\mathbb F_2\).

For each class the script computes the representative order
and divides the group order by the class size to obtain
the centralizer order. For cyclic extensions it also
computes the least positive power that belongs to the simple
subgroup. For the other extensions the third entry is unused.
The combined run matches all \(692\) rows across the \(20\)
tables, including multiplicities. The GAP script also checks
the prime-order class exchanges by conjugation in the
explicit groups. It checks the inner class stabilizers used
in Appendix~\ref{sec:outer-cert}, the order-nine obstructions
for \(U.2_2,U.2_3\), and the centralizer of order \(28\) in
\(\Aut(U)\).

\subsection{Outer images and joint compatibility}\label{sec:outer-cert}

The script enumerates all subgroups of each
outer wreath product by starting with the
identity subgroup, adjoining an element
not yet in a previously obtained subgroup,
and closing under multiplication.
Two identical subgroups are stored only once.
This reaches every subgroup because any
generating set can be adjoined one element
at a time. For rationality, test that each
coprime power of each element of the subgroup
is conjugate to that element in the subgroup.
For each tuple of class labels described in
Section~\ref{sec:p7many}, apply the subgroup
elements using both the permutation of the
factors and the outer actions at their
destination coordinates. Keep the subgroup
only if every required exchange occurs.
For \(A_7^2,A_8^2,A_9^2,A_7^3\), the counts
after these filters are \(4,4,4,26\).

For \(L^2\) and \(U^2\) with an interchange of the factors,
the GAP program enumerates the subgroups of the outer wreath
products using its subgroup lattice routines. It tests
rationality and applies the class actions computed in the
explicit almost simple groups. The combined run compares
the lists of subgroups element by element with those from the
Node.js enumeration. The lists agree and contain \(108\)
subgroups for \(L^2\) and \(87\) for \(U^2\).

For \(L^2,U^2\), fix a coset of \(N\) with
factor permutation \(\sigma\) and outer
coordinate automorphisms \(\gamma_j\).
At the start of a cycle choose a subgroup
\(B_i\) of the image of the actual return
centralizer in \(\Out(S_i)\).
For an outer return, use the cyclic subgroup
generated by its outer image. For inner returns
the following subgroups are used.
\[
\begin{array}{@{}lll@{}}
\toprule
 S_i & \text{Order of return} & B_i\\
\midrule
 L,U & 1 & \Out(S_i)\\
 L & 3 & \Out(L)\\
 L & 4 & \langle r^3\rangle\\
 L & 5 & \ker f_5\\
 L & 7 & \ker f_7\\
 U & 4,5,8,12 & \Out(U)\\
 U & 7 & \langle r\rangle\\
\bottomrule
\end{array}
\]
For any other inner return use the trivial
subgroup. To justify the table, the outer
image of an inner return's centralizer is
the stabilizer of its simple-group class by
\eqref{eq:classstabilizer}. For \(L\), the
\(3\)-class is unique and the three
\(4\)-classes remain distinct in \(L.2_1\).
In \(U\) each class of order \(4,5,8,12\)
is determined by its order and centralizer
order. The prime-order pairs of classes
give the listed sign kernels.

Count the base tuples \((h_j)_j\) in \(H\) such
that
\[
           h_{\sigma(i)}=\gamma_{\sigma(i)}
                            h_i\gamma_{\sigma(i)}^{-1}
          \quad\text{for all }i,
\]
with entry in \(B_i\) at the start of each
cycle. The equation expresses commutation
with the coordinate isomorphism
\(S_i\to S_{\sigma(i)}\). For such a tuple,
choose a lift at the start of each cycle
that commutes with the return, then
propagate along the cycle. This gives an
actual element of \(C_Q(g_0)\). Indeed, the
lift lies in the prescribed outer subgroup
and \(Q\) is its full preimage.
If \(b_0\) tuples are counted, the
centralizer bound is
\(|\sigma|b_0\prod_i c_i\), where
\(|\sigma|\) denotes the order of the
permutation. This is the same argument as
for \eqref{eq:basebits}, now with a
potentially nonabelian outer group.

Therefore the record for a configuration
consists of the values
\[
  a=\lcm_i(\ell_i a_i),\qquad
  c=|\sigma|b_0\prod_i c_i,\qquad
  v=\sum_i v_7(c_i),\qquad
  w=\frac1{|H|}\prod_i w_i ,
\]
where \(w_i=1/(\varphi(b_i)c_i)\) is the
return row weight. The probability of a
configuration is \(w\), since the coset
is uniform and the returns use independent
coordinates. Identical triples \((a,c,v)\)
are combined by adding their weights.
A compatible denominator satisfies \(a\mid d\),
\(d\ge c\) and \(v_7(d)\le v\).

Here is how the search exhibits a set of
configurations violating the joint
probability bound. In a flow network use
one node for each configuration, one for
each allowed denominator at most \(500\),
and one common node for the entire tail.
The source edge of a configuration has
capacity \(w\). A denominator edge to the
sink has capacity \(1/d\); the tail edge
has capacity equal to its reciprocal sum.
Connect each configuration to its compatible
denominators and to the tail with capacity
\(5\), larger than total demand \(1\).
After the numerical flow, take \(Y\) to
be the configurations reachable from
the source in the residual network.
The final check forms the union of
compatible denominators of \(Y\) directly.
It compares its exact reciprocal sum,
including the tail, with the exact sum
of the weights in \(Y\). A strict deficit
proves the contradiction independently
of the accuracy of the numerical search.

\subsection{Fiber comparisons}\label{sec:fibercert}

For a specified quotient \(Q=G/T\) and
prime support \(\mathcal P\) containing
\(\pi(T)\), select its rows with centralizer
orders \(C\) supported on \(\mathcal P\).
The selected quotient classes have required
mass \(\sum 1/C\). For one such row, an
upstairs denominator is supported on
\(\mathcal P\), is at least \(C\), and
is divisible by the order \(a\) of its
quotient representative. The support
follows from \(d\mid |T|C\).
Start with \(Z(\mathcal P,\infty)\) and,
through \(d=3000\), subtract \(1/d\)
when no selected row satisfies
\(a\mid d\) and \(C\le d\).
The full comparison for \(S_8\) is worked out in
Section~\ref{sec:s8example}.

The following comparisons round the required
mass down and the available mass up.
For \(S_n\) the rows are obtained directly
from the partitions of \(n\).
\begin{center}
\begin{tabular}{@{}lcrr@{}}
\toprule
Quotient & \(\mathcal P\) & Required \(>\) & Available \(<\)\\
\midrule
\(S_8\) & \(\{2,3\}\) & 0.6536 & 0.6019\\
\(S_{10}\) & \(\{2,3\}\) & 0.5748 & 0.5417\\
\(P\) & \(\{2,3\}\) & 0.6566 & 0.6251\\
\(L.2_1\) & \(\{2,3\}\) & 0.6571 & 0.5556\\
\(L.2^2\) & \(\{2,3\}\) & 0.6514 & 0.6019\\
\(L.D_{12}\) & \(\{2,3\}\) & 0.6407 & 0.4646\\
\(O\) & \(\{2,3,5\}\) & 0.8571 & 0.7146\\
\(O.2\) & \(\{2,3,5\}\) & 0.8571 & 0.8326\\
\(O.S_3\) & \(\{2,3,5\}\) & 0.8571 & 0.8122\\
\(U.(2^2)_{122}\) & \(\{2,3,5\}\) & 0.8571 & 0.7144\\
\(U.(2^2)_{133}\) & \(\{2,3,5\}\) & 0.8571 & 0.7584\\
\(S_{14}\) & \(\{2,3,5\}\) & 0.6280 & 0.5147\\
\bottomrule
\end{tabular}
\end{center}
Every required lower bound exceeds the available
upper bound. For the separate \(S_{14}\wr S_2\)
test, use the pair of partitions and the event
\(z_\lambda z_\mu\ge501\) from
Section~\ref{sec:p11p13}. Sum the reciprocals
of all \(d\ge501\) with the indicated support
and valuation bounds for the available mass.

\subsection{The logarithmic rounding}\label{sec:loground}

To bound \(\log n\) by rational numbers,
write \(n=2^m x\) with \(1\le x<2\) and
take \(t=(x-1)/(x+1)\). Use
\[
          \log x=2\sum_{j\ge0}\frac{t^{2j+1}}{2j+1},
          \qquad 0\le t<1/3 .
\]
Scale by \(10^{12}\) and sum the floors
of the first twenty terms to get a lower
bound on the scaled logarithm. The series
tail before scaling is at most
\[
 \frac{2(1/3)^{41}}{41(1-1/9)}<10^{-12}.
\]
The loss from the twenty floors is below
twenty scaled units, so adding \(21\) gives
an upper bound. Use the same calculation for
\(\log2\) at \(t=1/3\), and add the bounds
for \(m\log2\) and \(\log x\).

For \(L_1(p)\), sum the lower bounds for
\((\log j)/j\), rounding down after the
division, then subtract the upper bound on
\(\log2\). For \(D_6(p)\), use lower bounds
for the logarithms and round down at each
stage of the recurrence for \(B_6\).
Binary search gives a lower sixth root
at the working scale. This root exceeds
the upper bound on \(\log2\) in its range,
already from the contribution of the
\(3\)-cycle term. After subtraction, raising
the resulting positive number to the
sixth power preserves a lower bound.
This implements \eqref{eq:highmoment}.

For the upper bounds, let \(A_{j-1}\)
denote the Eulerian polynomial, with
\(A_0=1\). Then
\[
  \sum_{a\ge1}a^{j-1}x^a
        =\frac{xA_{j-1}(x)}{(1-x)^j}.
\]
This is obtained from \(\sum_{a\ge1}x^a=x/(1-x)\)
by repeated application of \(x\,d/dx\).
At \(x=1/r\) it gives an exact rational
coefficient of \((\log r)^j\) in the
cumulant \(\kappa_j\).
Multiply by an upper logarithm bound
and round up at scale \(10^{12j}\).
The upper moments follow from
\[
 M_0=1,\qquad M_s=\sum_{j=1}^s
     \binom{s-1}{j-1}\kappa_j M_{s-j},
 \qquad U_s(p)=Z(p)M_s .
\]
The recurrence follows by differentiating
the moment-generating function, which is
the exponential of the cumulant-generating
function. Its coefficients are nonnegative,
so upper bounds at each step stay upper
bounds. Clearing the scale factors and
the denominator of \(Z(p)\) reduces each
comparison to a strict inequality of
integers. For the contribution of \(r\le1000\)
and \(a\ge2\), subtract the coefficient
\(1/r\) before multiplication and rounding.
The first four resulting bounds, rounded
up to six decimal places, are
\(0.754376,2.351880,9.898362,55.113091\).

\subsection{The order-nine classes in \texorpdfstring{\(U\)}{U}}\label{sec:unitary}

We give the matrix calculation behind the
reflection test for \(U=\PSU_4(3)\).
An element of order \(9\) in \(U\) lifts to
a unipotent \(u=1+N\) of order \(9\) in
\(\mathrm{SU}_4(3)\), by taking the
\(3\)-part of a lift. The nilpotent part
has one Jordan block of size \(4\):
a block of size at most \(3\) would give
\(u^3=1\). Choose a Jordan basis
\(e_1,\ldots,e_4\) with \(Ne_{i+1}=e_i\).
If \(h\) is the invariant Hermitian
form, \(h(e_1,Nv)=0\) for all \(v\),
since \(u\) fixes \(e_1\). Thus \(e_1\)
is orthogonal to \(e_1,e_2,e_3\) and
\(h(e_1,e_4)\ne0\) by nondegeneracy.

An isometry \(T\) conjugating \(u\)
to \(u^2\) preserves the flag of
kernels of the powers of \(N\).
Indeed, the nilpotent part of \(u^2\)
is \(2N+N^2=N(2+N)\), with \(2+N\)
invertible. In the Jordan basis
\(T\) is upper triangular and
\(TN=(2N+N^2)T\). Comparing first
superdiagonal entries gives diagonal
entries \(a,2a,a,2a\) over
\(\mathbb F_9\). Since the Hermitian
involution is cubing, preservation of
\(h(e_1,e_4)\) gives \(2a^4=1\).
Therefore \(\det T=-1\).
For an isometry centralizing \(u\),
the diagonal entries are all \(a\)
and the same form calculation gives
\(a^4=1\), so the determinant is \(1\).

The determinant is unchanged on
passing to the projective group:
a scalar unitary matrix has fourth
power of its scalar equal to \(1\).
A scalar multiple of a unipotent
can be unipotent only for scalar
\(1\), so the conjugation and
centralization conclusions also
hold projectively. The table of
\(U.4=\mathrm{PGU}_4(3)\) has a unique
class of order \(9\).
Its \(U\)-classes form a free orbit
of \(\langle r\rangle\) of size four,
because its centralizer has trivial
image in \(\mathrm{PGU}_4(3)/U\).
The square map on these classes is
\(r^2\), the determinant \(-1\)
coset. Index the classes by
\(\mathbb Z/4\mathbb Z\) with \(r\)
acting as translation by \(1\).
A reflection acts as \(i\mapsto b-i\)
for some \(b\), and can take \(i\)
to \(i+2\) for at most two of the
four indices. Each reflection extension
therefore leaves some element of order
\(9\) unconjugated to its square.


\begin{thebibliography}{99}
\raggedright
\bibitem{amo}
Z.~Arad, M.~Muzychuk and A.~Oliver,
\emph{On groups with conjugacy classes of distinct sizes},
J. Algebra \textbf{280} (2004), 537--576.
\href{https://doi.org/10.1016/j.jalgebra.2004.03.029}{doi:10.1016/j.jalgebra.2004.03.029}.

\bibitem{ctbllib}
T.~Breuer, \emph{The GAP Character Table Library}, version~1.3.11, 2025.
\url{https://www.math.rwth-aachen.de/~Thomas.Breuer/ctbllib/}.

\bibitem{carter}
R.~W.~Carter, \emph{Simple Groups of Lie Type}, Wiley, 1989.

\bibitem{atlas}
J.~H.~Conway, R.~T.~Curtis, S.~P.~Norton, R.~A.~Parker and R.~A.~Wilson,
\emph{Atlas of Finite Groups}, Clarendon Press, Oxford, 1985.

\bibitem{jordan}
J.~D.~Dixon and B.~Mortimer,
\emph{Permutation Groups}, Graduate Texts in Mathematics 163, Springer, New York, 1996.

\bibitem{feit}
W.~Feit and G.~M.~Seitz,
\emph{On finite rational groups and related topics},
Illinois J. Math. \textbf{33} (1989), 103--131.

\bibitem{flavell}
P.~Flavell,
\emph{A Hall--Higman--Shult type theorem for arbitrary finite groups},
Invent. Math. \textbf{164} (2006), 361--397.
\href{https://doi.org/10.1007/s00222-005-0482-8}{doi:10.1007/s00222-005-0482-8}.

\bibitem{gap}
The GAP Group, \emph{GAP -- Groups, Algorithms, and Programming},
version~4.12.1, 2022. \url{https://www.gap-system.org/}.

\bibitem{guo}
J.~Guo, Y.~Liu and H.~Xiong,
\emph{Abelian composition factors of finite rational groups},
\href{https://arxiv.org/abs/2610.09368v1}{arXiv:2610.09368v1}, 2026.

\bibitem{james}
G.~D.~James,
\emph{The Representation Theory of the Symmetric Groups},
Lecture Notes in Mathematics 682, Springer, Berlin, 1978.

\bibitem{kourovka}
E.~I.~Khukhro and V.~D.~Mazurov (eds.),
\emph{The Kourovka Notebook. Unsolved Problems in Group Theory},
21st ed., Problem~16.3.
\href{https://kourovkanotebookorg.wordpress.com/}{Kourovka Notebook website}.

\bibitem{knorr}
R.~Kn\"orr, W.~Lempken and B.~Thielcke,
\emph{The \(S_3\)-conjecture for solvable groups},
Israel J. Math. \textbf{91} (1995), 61--76.

\bibitem{markel}
F.~M.~Markel,
\emph{Groups with many conjugate elements},
J. Algebra \textbf{26} (1973), 69--74.

\bibitem{rosser}
J.~B.~Rosser and L.~Schoenfeld,
\emph{Approximate formulas for some functions of prime numbers},
Illinois J. Math. \textbf{6} (1962), 64--94.

\bibitem{rowley}
P.~J.~Rowley,
\emph{Finite groups admitting a fixed-point-free automorphism group},
J. Algebra \textbf{174} (1995), 724--727.
\href{https://doi.org/10.1006/jabr.1995.1148}{doi:10.1006/jabr.1995.1148}.

\bibitem{zhang}
J.~P.~Zhang,
\emph{Finite groups with many conjugate elements},
J. Algebra \textbf{170} (1994), 608--624.
\href{https://doi.org/10.1006/jabr.1994.1356}{doi:10.1006/jabr.1994.1356}.

\bibitem{zhou}
W.~Zhou and I.~Gorshkov,
\emph{On \(\{2,3,5\}\)-groups with conjugacy classes of distinct sizes},
\href{https://arxiv.org/abs/2606.22244v1}{arXiv:2606.22244v1}, 2026.
\end{thebibliography}
\end{document}